\documentclass[11pt,reqno]{amsart}
\usepackage[T1]{fontenc}
\usepackage{amsmath,amssymb,amsthm,mathtools}
\usepackage[a4paper,margin=26mm]{geometry}
\usepackage{enumitem,needspace}
\usepackage{hyperref}
\hypersetup{hidelinks,pdftitle={Sharp integral Liouville dichotomy for fractional semilinear inequalities},pdfauthor={Mohamed Jleli and Bessem Samet}}
\allowdisplaybreaks[2]
\numberwithin{equation}{section}
\newtheorem{theorem}{Theorem}
\newtheorem{corollary}{Corollary}
\newtheorem{lemma}{Lemma}[section]
\newtheorem{proposition}[lemma]{Proposition}
\theoremstyle{definition}
\newtheorem*{definition}{Definition}
\newtheorem*{remark}{Remark}
\newcommand{\RN}{\mathbb R^N}
\newcommand{\I}{I_{2s}}
\newcommand{\supp}{\operatorname{supp}}
\newcommand{\PV}{\operatorname{P.V.}}
\newcommand{\Lip}{\operatorname{Lip}}
\newcommand{\dd}{\,d}
\setlist[enumerate]{leftmargin=*,itemsep=3pt,topsep=3pt}
\makeatletter
\renewcommand\subsection{\@startsection{subsection}{2}{\z@}%
  {.8\linespacing\@plus.5\linespacing}{.45\linespacing}{\normalfont\bfseries}}
\makeatother
\title[Sharp integral Liouville dichotomy]{Sharp integral Liouville dichotomy for fractional semilinear inequalities}
\author{Mohamed Jleli and Bessem Samet}
\thanks{Department of Mathematics, College of Science, King Saud University, P.O. Box 2455, Riyadh 11451, Saudi Arabia. Corresponding author: Mohamed Jleli. E-mail addresses: jleli@ksu.edu.sa (M. Jleli), bsamet@ksu.edu.sa (B. Samet).}
\begin{document}
\begin{abstract}
We establish a sharp Liouville dichotomy, valid in every spatial dimension, for nontrivial nonnegative distributional supersolutions of $(-\Delta)^s u\ge f(u)$ in $\RN$, where $0<s<1$, $f$ is continuous, $f(0)=0$ and $f(t)>0$ for $t>0$. If $N\le2s$, no such supersolution exists. If $N>2s$, existence is equivalent to $\int_0^1 f(t)t^{-1-N/(N-2s)}\dd t<\infty$. For power nonlinearities, this recovers the exact Serrin threshold. The criterion depends only on the behavior of $f$ near zero and requires neither monotonicity nor convexity nor asymptotic power assumptions. In particular, it applies to nonlinearities whose quotient by the critical Serrin power oscillates or is unbounded near zero. A canonical radial minorant and a symmetrized Riesz-potential identity establish necessity in the natural weighted integrability class, including unbounded and nonradial supersolutions. An endpoint weak Harnack inequality at the Serrin exponent, combined with our integral bound, yields universal local integrability estimates. In the existence regime, a mass-constrained Schauder argument constructs arbitrarily small positive radial supersolutions, strictly decreasing in radius, with exact fundamental-solution asymptotics at infinity, satisfying the associated equality outside a compact set.
\end{abstract}
\maketitle
\enlargethispage{3pt}

\section{Introduction and main results}
We investigate the existence of nontrivial nonnegative distributional supersolutions of the semilinear fractional inequality
\begin{equation}\label{eq:problem}
(-\Delta)^s u\ge f(u)\quad\text{in }\RN,\qquad u\ge0,\quad u\not\equiv0,
\end{equation}
under the assumptions
\begin{equation}\label{eq:hyp}
\begin{gathered}
0<s<1,\qquad N\in\mathbb N,\quad N\ge1,\qquad f\in C([0,\infty)),\\
f(0)=0,\qquad f(t)>0\quad(t>0).
\end{gathered}
\end{equation}

Liouville-type theorems for semilinear elliptic inequalities provide a natural starting point for the study of existence and a priori estimates. In the classical case, the critical exponent for the inequality
\[
-\Delta u\ge u^p\quad\text{in }\RN,\qquad N\ge3,
\]
is the Serrin exponent $N/(N-2)$, rather than the Sobolev exponent $(N+2)/(N-2)$ associated with the corresponding equation (see Gidas and Spruck \cite{GS}). Positive supersolutions of the inequality exist precisely when $p>N/(N-2)$. For general nonlinearities, the question is to identify a condition on $f$ which plays the role of this critical threshold.

In this direction, Armstrong and Sirakov \cite{AS} established that, if $N\ge3$ and $f$ is continuous and positive on $(0,\infty)$, the inequality
\[
-\Delta u\ge f(u)\quad\text{in }\RN\setminus B_R
\]
has no positive supersolution in any exterior domain provided that
\[
\liminf_{t\downarrow0}\frac{f(t)}{t^{N/(N-2)}}>0.
\]
This criterion allows general nonlinearities but requires a uniform pointwise lower bound near zero.

Alarc\'on, Garc\'ia-Meli\'an and Quaas \cite{AGQ} obtained an optimal integral criterion for the same exterior-domain problem. Under the sole assumptions that $N\ge3$ and $f$ is continuous and positive on $(0,\infty)$, they established the existence of positive weak $C^1$ supersolutions in exterior domains if and only if
\begin{equation}\label{eq:localcriterion}
\int_0^1\frac{f(t)}{t^{2(N-1)/(N-2)}}\dd t<\infty.
\end{equation}
For existence in the whole space, their construction in \cite{AGQ} additionally assumes that $f$ is nondecreasing near zero. Their results show that the integral behavior of the nonlinearity may be more informative than a pointwise comparison with a critical power.

In the fractional setting, for $N>2s$ we set
\[
m=N-2s,\qquad \kappa=\frac{N}{N-2s}.
\]
The exponent $\kappa$ is the fractional Serrin exponent. In particular, for $N\ge2$ and $p>1$, the power inequality
\[
(-\Delta)^s u\ge u^p\quad\text{in }\RN
\]
admits nontrivial nonnegative viscosity supersolutions precisely when $p>\kappa$ (see Felmer and Quaas \cite{FQ}).

For general nonlinearities, Biswas and Quaas \cite{BQ} proved that, when $N>2s$ and $f$ is continuous and positive on $(0,\infty)$, the inequality
\[
(-\Delta)^s u\ge f(u)\quad\text{in }\RN\setminus B_R,
\qquad u\ge0\quad\text{in }\RN,
\]
has no continuous positive supersolution in any exterior domain if
\begin{equation}\label{eq:BQ}
\liminf_{t\downarrow0}\frac{f(t)}{t^\kappa}>0.
\end{equation}
This provides a fractional counterpart of the pointwise nonexistence criterion of Armstrong and Sirakov. However, it does not determine what happens when the critical quotient tends to zero or has arbitrarily small values near zero.

The preceding results motivate the main question of this paper: can the fractional whole-space problem be characterized by an optimal integral condition, without imposing monotonicity, convexity or asymptotic power growth on $f$? The fundamental solution of $(-\Delta)^s$ suggests a natural candidate. Indeed, for $a>0$, the change of variables $t=ar^{-m}$ yields
\[
\int_1^\infty r^{N-1}f(ar^{-m})\dd r
=\frac{a^\kappa}{m}\int_0^a\frac{f(t)}{t^{\kappa+1}}\dd t.
\]
We are thus led to consider
\begin{equation}\label{eq:Js}
J_s(t)=\int_0^t\frac{f(\tau)}{\tau^{\kappa+1}}\dd\tau,
\qquad t>0.
\end{equation}
The finiteness of this integral is independent of the upper endpoint. Moreover, for $N\ge3$, the exponent $\kappa+1$ reduces to the exponent in \eqref{eq:localcriterion} as $s\uparrow1$.

The distinction between a pointwise condition and an integral one is already apparent for the model nonlinearity
\[
f(t)=\frac{t^\kappa}{[\log(e/t)]^\gamma},\qquad 0<t\le1,\quad \gamma>0.
\]
Here $f(t)/t^\kappa\to0$ as $t\downarrow0$ for every $\gamma>0$, whereas
\[
J_s(1)=\int_1^\infty v^{-\gamma}\dd v<\infty
\quad\Longleftrightarrow\quad \gamma>1.
\]
Thus \eqref{eq:BQ} cannot distinguish two different integral regimes, even for this simple family.

The absence of monotonicity is a central difficulty. A lower estimate for a positive supersolution does not in general yield a lower estimate for the reaction.
Spherical averaging also need not preserve the nonlinear inequality. It is therefore essential to exploit the order structure of supersolutions in a way that retains the original reaction. The radial reduction in \cite{AGQ} provides a motivation in the local case, but a nonlocal counterpart requires different tools. In the fractional setting, the natural geometric and analytic ingredients are reflections and potential theory (see \cite{CLL,GV}; see also \cite{VS} for symmetrization by polarizations).

A second difficulty is that radial symmetry no longer reduces the equation to an ordinary differential equation. In particular, the one-dimensional analysis used in \cite{AGQ} is not directly available. To preserve the integral information on $f$, one needs a relation between the values of a radial supersolution and the spatial distribution of its reaction. The Riesz-potential formulation offers an appropriate framework for this purpose.

The existence question raises a complementary issue. Replacing $f$ by its nondecreasing majorant
\[
f^*(t)=\max_{0\le\tau\le t}f(\tau)
\]
may destroy the finiteness of $J_s(1)$; narrow peaks of $f$ may contribute little to the integral while their majorant contributes substantially more. A construction based directly on the total reaction mass, rather than on a monotone envelope, is therefore needed to retain the full scope of the proposed criterion.

A further objective is to obtain universal estimates for general nonlinearities. For $f(t)=t^p$ with $p>\kappa$, the scaling
\[
u_\lambda(x)=\lambda^{2s/(p-1)}u(\lambda x),
\qquad \lambda>0,
\]
preserves the inequality. For a general $f$, this invariance is lost, and a quantitative description must be adapted to the nonlinearity itself. The integral functional \eqref{eq:Js} is a natural candidate for recovering the appropriate scale. We also address the complementary range $N\le2s$, where no finite Serrin exponent is available. For exterior-domain nonexistence in that range under additional assumptions on the reaction, see \cite{BQ}.

We now give the precise solution framework and state our results for the whole-space problem.

For $\phi\in C_c^\infty(\RN)$, write $L=(-\Delta)^s$ with the normalization
\[
L\phi(x)=c_{N,s}\PV\int_{\RN}\frac{\phi(x)-\phi(y)}{|x-y|^{N+2s}}\dd y,
\qquad c_{N,s}=\frac{2^{2s}\Gamma(N/2+s)}{\pi^{N/2}|\Gamma(-s)|}.
\]
Here $\PV$ denotes the Cauchy principal value, obtained by integrating over $\{|x-y|>\varepsilon\}$ and letting $\varepsilon\downarrow0$, and $\Gamma$ is the gamma function. We use the natural tail space
\[
L_{2s}=\left\{w\in L^1_{\mathrm{loc}}(\RN):\int_{\RN}\frac{|w(x)|}{1+|x|^{N+2s}}\dd x<\infty\right\}.
\]
For $\phi\in C_c^\infty(\RN)$, the symmetric second difference formula gives the boundedness of $L\phi$. Outside a sufficiently large ball containing $\supp\phi$, the integral representation gives decay of order $|x|^{-N-2s}$. Consequently,
\begin{equation}\label{eq:tailtest}
|L\phi(x)|\le C_\phi(1+|x|)^{-N-2s},\qquad x\in\RN,
\end{equation}
where $C_\phi$ depends on $\phi,N,s$ and, for tests supported in a fixed ball, can be bounded by a constant times $\|\phi\|_{C^2}$. Thus, for $w\in L_{2s}$, we define $Lw$ in distributions by
\[
\langle Lw,\phi\rangle=\int_{\RN}wL\phi\dd x,\qquad \phi\in C_c^\infty(\RN).
\]
\begin{definition}
A supersolution of \eqref{eq:problem} is a measurable function $u\in L_{2s}$, nonnegative almost everywhere (a.e.) and positive on a set of positive measure, such that $f(u)\in L^1_{\mathrm{loc}}(\RN)$ and
\begin{equation}\label{eq:dist}
\int_{\RN}uL\phi\dd x\ge\int_{\RN}f(u)\phi\dd x\qquad(0\le\phi\in C_c^\infty(\RN)).
\end{equation}
\end{definition}
We always choose a nonnegative representative of $u$ when evaluating $f(u)$.

\begin{theorem}\label{thm:main}
Assume \eqref{eq:hyp}.
\begin{enumerate}[label=(\roman*)]
\item If $N\le2s$, then \eqref{eq:problem} has no supersolution.
\item If $N>2s$, then \eqref{eq:problem} admits a supersolution if and only if
\[
\int_0^1\frac{f(t)}{t^{1+N/(N-2s)}}\dd t<\infty.
\]
Moreover, whenever this condition holds, for every $A>0$ there exists a positive continuous radial supersolution $u$, strictly decreasing in $|x|$, such that $0<u\le A$ in $\RN$.
\end{enumerate}
\end{theorem}

If $N>2s$ and $J_s(1)<\infty$, define
\[
Q(t)=t^{\kappa-1}J_s(t),\qquad t>0.
\]
The positivity of $f$ and integrability in \eqref{eq:Js} imply that $J_s$ is continuous, positive and strictly increasing on $(0,\infty)$, with $J_s(t)\to0$ as $t\downarrow0$. Thus $Q$ is continuous and strictly increasing from zero to infinity, since $Q(t)\ge t^{\kappa-1}J_s(1)$ for $t\ge1$. Its inverse $Q^{-1}$ is well defined on $(0,\infty)$ and tends to zero at zero.

For a measurable set $\Omega\subset\RN$, we denote by $L^{\kappa,\infty}(\Omega)$ the weak Lebesgue space consisting of measurable functions $v$ such that the quasi-norm
\[
\|v\|_{L^{\kappa,\infty}(\Omega)}:=\sup_{t>0}t\,|\{x\in\Omega:|v(x)|>t\}|^{1/\kappa}
\]
is finite. We write $v\in L^{\kappa,\infty}_{\mathrm{loc}}(\RN)$ if $v\in L^{\kappa,\infty}(B_R(z))$ for every ball $B_R(z)$.

\begin{corollary}\label{cor:main}
Assume \eqref{eq:hyp}, $N>2s$ and $J_s(1)<\infty$. There exist constants $C_{N,s},K_{N,s}>0$, depending only on $N,s$, such that every supersolution $u$ satisfies, for all $z\in\RN$ and $R,a>0$,
\begin{equation}\label{eq:localbound}
u\ge a\text{ a.e. in } B_R(z)\quad\Longrightarrow\quad R^{2s}Q(a)\le C_{N,s}.
\end{equation}
For fixed $N\ge3$ and $s_0\in(0,1)$, both $C_{N,s}$ and $K_{N,s}$ can be chosen uniformly for $s\in[s_0,1)$.
Moreover, every supersolution satisfies the endpoint weak Harnack inequality
\[
\frac{\|u\|_{L^{\kappa,\infty}(B_R(z))}}{|B_R|^{1/\kappa}}
\le K_{N,s}\operatorname*{ess\,inf}_{B_R(z)}u,
\qquad z\in\RN,\ R>0.
\]
Combining this with \eqref{eq:localbound} yields the universal distribution estimate, for all $z\in\RN$ and $R,t>0$,
\begin{equation}\label{eq:weak}
\frac{|\{x\in B_R(z):u(x)>t\}|}{|B_R(z)|}\le\min\left\{1,\left(\frac{K_{N,s}Q^{-1}(C_{N,s}R^{-2s})}{t}\right)^\kappa\right\}.
\end{equation}
In particular, $u\in L^{\kappa,\infty}_{\mathrm{loc}}(\RN)$. Moreover, $u\in L^q_{\mathrm{loc}}(\RN)$ for every $0<q<\kappa$, and
\begin{equation}\label{eq:Lq}
\left(\frac1{|B_R(z)|}\int_{B_R(z)}u^q\dd x\right)^{1/q}
\le K_{N,s}\left(\frac{\kappa}{\kappa-q}\right)^{1/q} Q^{-1}(C_{N,s}R^{-2s}).
\end{equation}
For fixed $f,N,s$, the normalized quasi-norm $|B_R|^{-1/\kappa}\|u\|_{L^{\kappa,\infty}(B_R(z))}$ and each mean in \eqref{eq:Lq} tend to zero as $R\to\infty$, uniformly in $u$ and $z$.
\end{corollary}

For $N>2s$, the Riesz potential of a positive measure $\mu$ is
\[
\I\mu(x)=d_{N,s}\int_{\RN}|x-y|^{-m}\dd\mu(y),
\qquad d_{N,s}=\frac{\Gamma(m/2)}{2^{2s}\pi^{N/2}\Gamma(s)}.
\]
For densities we write $\I g=\I(g\,dx)$; the same notation applies to signed bounded compactly supported densities.

We use global H\"older spaces with bounded functions and bounded derivatives up to the indicated integer order. For the regularity statement below, let $\Lambda_*(\RN)$ denote the bounded Zygmund class, consisting of bounded continuous functions $v$ for which
\[
[v]_{\Lambda_*}:=\sup_{x\in\RN,\,h\ne0}\frac{|v(x+h)+v(x-h)-2v(x)|}{|h|}<\infty.
\]

\begin{corollary}\label{cor:qualitative}
Assume \eqref{eq:hyp}, $N>2s$ and $J_s(1)<\infty$. For every $A>0$, the supersolution in Theorem~\ref{thm:main}(ii) can be chosen with the following additional properties. There is a nonzero nonnegative $\rho_A\in C_c^\infty(\RN)$ such that, with $g_A=f(u)+\rho_A\in C(\RN)\cap L^1(\RN)\cap L^\infty(\RN)$,
\begin{equation}\label{eq:potential}
u=\I g_A,\qquad Lu=g_A\quad\text{in }\RN.
\end{equation}
The second identity holds in distributions and pointwise in the principal-value sense. Moreover,
\begin{equation}\label{eq:regularity}
u\in\begin{cases}
C^{0,2s}(\RN),&0<s<1/2,\\
\Lambda_*(\RN),&s=1/2,\\
C^{1,2s-1}(\RN),&1/2<s<1,
\end{cases}
\end{equation}
There exists $R_0>0$ such that
\begin{equation}\label{eq:asympt}
Lu=f(u)\quad\text{in }\RN\setminus B_{R_0},\qquad
\lim_{|x|\to\infty}|x|^m u(x)=d_{N,s}\int_{\RN}g_A(x)\dd x\in(0,\infty).
\end{equation}
\end{corollary}

\begin{remark}
The following observations illustrate the scope of the main results and clarify some of their consequences.
\begin{enumerate}[label=(\roman*)]
\item For $N>2s$ and $f(t)=t^p$, $p>0$, we have $J_s(1)=\int_0^1 t^{p-\kappa-1}\dd t<\infty$ if and only if $p>\kappa$. By Theorem~\ref{thm:main}, this is precisely the existence condition. In this case, $Q(t)=t^{p-1}/(p-\kappa)$, and \eqref{eq:Lq} gives
\[
\left(\frac1{|B_R(z)|}\int_{B_R(z)}u^q\dd x\right)^{1/q}\le C_{N,s,p,q}R^{-2s/(p-1)},\qquad 0<q<\kappa.
\]
The decay exponent $2s/(p-1)$ is optimal for estimates uniform over all supersolutions. Indeed, fix a bounded positive supersolution $v$ given by Theorem~\ref{thm:main}(ii), and put
\[
\beta=\frac{2s}{p-1},\qquad v_R(x)=R^{-\beta}v(x/R),\qquad R>0.
\]
To check that $v_R$ is a supersolution, take any nonnegative $\phi\in C_c^\infty(\RN)$ and set $\psi(y)=\phi(Ry)$. Changing variables in the principal-value formula gives $L\psi(y)=R^{2s}(L\phi)(Ry)$. Since $\beta+2s=\beta p$, the distributional inequality for $v$ yields
\begin{align*}
\int_{\RN}v_R L\phi\dd x
&=R^{N-\beta-2s}\int_{\RN}v L\psi\dd y\\
&\ge R^{N-\beta p}\int_{\RN}v(y)^p\phi(Ry)\dd y
=\int_{\RN}v_R^p\phi\dd x.
\end{align*}
The function $v_R$ is positive and bounded, so it belongs to $L_{2s}$ and $v_R^p\in L^1_{\mathrm{loc}}(\RN)$. Thus $v_R$ is also a supersolution. Moreover, changing variables $x=Ry$ yields
\[
\left(\frac1{|B_R|}\int_{B_R}v_R^q\dd x\right)^{1/q}
=R^{-\beta}\left(\frac1{|B_1|}\int_{B_1}v^q\dd y\right)^{1/q}.
\]
The last factor is finite and strictly positive, independently of $R$. Letting $R\to\infty$ shows that no larger decay exponent can hold with a constant independent of the supersolution.
\item For $N>2s$, condition \eqref{eq:BQ} of \cite{BQ} implies $J_s(1)=\infty$. The converse is false. For example, set
\[
f(t)=t^\kappa\frac{2+\sin(t^{-2})}{[\log(e/t)]^\gamma},\qquad 0<t\le1,\quad \gamma\in\mathbb R,
\]
with $f(0)=0$ and any positive continuous extension for $t>1$. Since $1\le2+\sin(t^{-2})\le3$, $J_s(1)$ is finite precisely when
\[
\int_0^1\frac{\dd t}{t[\log(e/t)]^\gamma}=\int_1^\infty v^{-\gamma}\dd v<\infty.
\]
By Theorem~\ref{thm:main}, existence holds exactly when $\gamma>1$. In particular, $0<\gamma\le1$ gives nonexistence although \eqref{eq:BQ} fails. This comparison concerns the whole-space problem; our argument does not establish an exterior-domain dichotomy.
\item When $N>2s$, the ratio $f(t)/t^\kappa$ may be unbounded near zero even when $J_s(1)<\infty$. Choose $\xi\in C_c^\infty((-1,1))$ with $0\le\xi\le1$ and $\xi(0)=1$, and set
\[
f(e^{-x})=e^{-\kappa x}\left[(1+x)^{-2}+\sum_{n=1}^\infty 2^n\xi\big(2^{2n}(x-3n)\big)\right],\qquad x\ge0.
\]
Set $f(0)=0$ and extend $f$ continuously and positively for $t>1$. The disjoint bump supports and $2^ne^{-3\kappa n}\to0$ ensure continuity at zero. The substitution $t=e^{-x}$ gives
\[
J_s(1)=1+\left(\int_{-1}^1\xi(r)\dd r\right)\sum_{n=1}^\infty 2^{-n}<\infty,
\]
whereas $f(e^{-3n})e^{3\kappa n}\ge2^n$. Thus Theorem~\ref{thm:main} gives existence even though the critical quotient is unbounded near zero. For each fixed $\varepsilon>0$, the upper envelope of $f(t)/t^\kappa$ on $[te^{-\varepsilon},te^{\varepsilon}]$ retains each peak on a logarithmic interval of fixed length. Its integral against $dt/t$ therefore diverges, so imposing its integrability would exclude this example.
\item Let $u$ be a supersolution as in Corollary~\ref{cor:qualitative}. At $s=1/2$, the Zygmund bound in \eqref{eq:regularity} implies $u\in C^{0,\gamma}(\RN)$ for every $0<\gamma<1$. Indeed, writing $\Delta_h u(x)=u(x+h)-u(x)$, we have
\[
|\Delta_h u(x)|\le \tfrac12|\Delta_{2h}u(x)|+\tfrac12[u]_{\Lambda_*}|h|.
\]
For $0<|h|<1$, choose the integer $n\ge1$ with $1\le2^n|h|<2$. Iteration gives $|\Delta_h u(x)|\le 2^{1-n}\|u\|_{L^\infty(\RN)}+(n/2)[u]_{\Lambda_*}|h|$. Since $n\le1+\log_2(1/|h|)$, this is bounded by $C_\gamma|h|^\gamma$ for every $0<\gamma<1$, with $C_\gamma$ depending on $\gamma$ and $\|u\|_{L^\infty(\RN)}+[u]_{\Lambda_*}$. For $|h|\ge1$, the same bound follows from boundedness of $u$. The regularity in \eqref{eq:regularity} concerns the constructed supersolution, since $Lu-f(u)\,dx$ need not have a bounded density for an arbitrary supersolution. Positivity, continuity and \eqref{eq:asympt} give
\[
c(1+|x|)^{-m}\le u(x)\le C'(1+|x|)^{-m}\quad(x\in\RN)
\]
for some $c,C'>0$ depending on the constructed supersolution. The two-sided bounds imply that, for every finite $q>0$,
\[
u\in L^q(\RN)\quad\Longleftrightarrow\quad q>\kappa,\qquad u\in L^{\kappa,\infty}(\RN)\setminus L^\kappa(\RN).
\]

\item For fixed $N\ge3$ and $f$, monotone convergence gives
\[
\lim_{s\uparrow1}J_s(1)=\int_0^1\frac{f(t)}{t^{2(N-1)/(N-2)}}\dd t,
\]
recovering the local criterion of \cite{AGQ}. By the uniformity in Corollary~\ref{cor:main}, the bound remains uniform as $s\uparrow1$. For fixed $R,a>0$, $R^{2s}a^{\kappa-1}J_s(a)\to R^2a^{2/(N-2)}J_1(a)$, where $J_1(a)=\int_0^a f(t)t^{-1-N/(N-2)}\dd t$. Indeed, $J_s(a)\to J_1(a)$ by monotone convergence on $(0,\min(a,1))$ and, if $a>1$, dominated convergence on $[1,a]$. These limits concern the criterion and the estimate; no convergence of supersolutions is asserted.
\end{enumerate}
\end{remark}

The rest of the paper is organized as follows. Section~2 develops a geometric reduction to radially nonincreasing supersolutions that preserves the original nonlinearity, thereby avoiding any monotonicity assumption on $f$. It also establishes symmetrized Riesz-potential estimates that replace the ordinary differential inequalities available in the local setting. In Section~3, we first treat the case $N\le2s$ separately and then use these tools to derive the necessary integral condition and, through an endpoint weak Harnack inequality, universal estimates. Section~4 uses a mass-constrained Schauder fixed point argument to construct supersolutions directly from $f$, without resorting to monotone majorants, and establishes their qualitative properties.

\section{Potential estimates and geometric reduction}
In this section, $N>2s$. Throughout the proofs, $C,c>0$ depend only on $N,s$, unless otherwise specified, and may vary from line to line. We write $\omega_{N-1}=|\mathbb S^{N-1}|$, with $\omega_0=2$. For a function $v$ radial about the origin, we use $v(r)$ for its radial profile, where $r=|x|$. Unqualified norms $\|\cdot\|_p$ refer to $L^p(\RN)$, for $1\le p\le\infty$.

We equip $L_{2s}$ with the norm
\[
\|w\|_{L_{2s}}=\int_{\RN}\frac{|w(x)|}{1+|x|^{N+2s}}\dd x.
\]

We first record the Riesz decomposition and the estimates needed for distributional supersolutions (see Landkof \cite{Landkof} for the classical potential-theoretic background).

\begin{lemma}\label{lem:riesz}
Let $w\in L_{2s}$ be nonnegative a.e.\ and satisfy $Lw\ge0$ in distributions. Then $\mu=Lw$ is a positive Radon measure and there exists $c_0\ge0$ such that
\[
w=\I\mu+c_0\quad\text{a.e. in }\RN.
\]
Moreover,
\begin{equation}\label{eq:moment}
\int_{\RN}(1+|y|)^{-m}\dd\mu(y)<\infty,\qquad
\lim_{R\to\infty}\frac1{|B_R|}\int_{B_R}w\dd x=c_0.
\end{equation}
If, in addition, $w$ is a supersolution of \eqref{eq:problem}, then $c_0=0$, $\mu\ne0$, and there exists $c_w>0$ such that
\begin{equation}\label{eq:lower}
w(x)\ge c_w(1+|x|)^{-m}\quad\text{a.e. in }\RN.
\end{equation}
\end{lemma}
\begin{proof}
\textit{Step 1.} Since $Lw\ge0$ in distributions, $\mu=Lw$ is a positive Radon measure. Let $\eta\in C_c^\infty(B_1)$ be a nonnegative radially nonincreasing mollifier with $\int_{\RN}\eta\dd x=1$. For $0<\delta\le1$, set
\[
\eta_\delta(x)=\delta^{-N}\eta(x/\delta),\qquad w_\delta=w*\eta_\delta,\qquad \mu_\delta=\mu*\eta_\delta.
\]
By the triangle inequality, for $|h|\le1$,
\[
C^{-1}(1+|x|^{N+2s})\le 1+|x-h|^{N+2s}\le C(1+|x|^{N+2s}).
\]
Thus translations by such $h$ are uniformly bounded in $L_{2s}$. Approximating $w$ in the weighted $L^1$ norm by compactly supported smooth functions (first truncate at a large radius, then approximate on a bounded set), we obtain $\|w(\cdot-h)-w\|_{L_{2s}}\to0$ as $h\to0$. In particular,
\[
\|w_\delta-w\|_{L_{2s}}\le\int_{B_\delta}\eta_\delta(h)\|w(\cdot-h)-w\|_{L_{2s}}\dd h\to0.
\]
The weight has a positive lower bound on each compact set, so $w_\delta\to w$ also in $L^1_{\mathrm{loc}}(\RN)$.

For $0<\varepsilon\le1$, define the integrable radially nonincreasing kernel $K_\varepsilon$ and the associated operator by
\[
K_\varepsilon(h)=\min\{|h|^{-N-2s},\varepsilon^{-N-2s}\},\qquad
L_\varepsilon v(x)=c_{N,s}\int_{\RN}(v(x)-v(y))K_\varepsilon(x-y)\dd y.
\]
For $v\in L_{2s}$ the integral is finite wherever $v(x)$ is finite: the kernel is bounded on bounded sets and comparable at infinity to the weight of $L_{2s}$. If $v$ is also smooth, the local symmetric second difference is $O(|h|^2)$, uniformly for $x$ in a fixed compact set. Since $\int_0^1 r^{1-2s}\dd r<\infty$, the principal value exists, and
\[
|L_\varepsilon v(x)-Lv(x)|\le C\int_0^\varepsilon r^{1-2s}\dd r=O(\varepsilon^{2-2s})
\]
locally uniformly in $x$, with the constant depending on the compact set and $v$. Here $Lv(x)$ denotes the pointwise principal value. For each fixed $\varepsilon$, $L_\varepsilon v$ is continuous when $v$ is smooth, by dominated convergence, using the bounded kernel locally and the tail weight at infinity. Hence the pointwise principal value is continuous as well. For a test function $\phi$ supported in $B_D$, with $D\ge1$, the symmetric second difference is bounded by $\|D^2\phi\|_\infty |h|^2$ for $|h|\le1$ and by $4\|\phi\|_\infty$ for $|h|>1$. Integrating these bounds gives a uniform bound for $L_\varepsilon\phi$ on $B_{2D}$. For $|x|>2D$, we have $\phi(x)=0$ and $|x-y|\ge |x|/2$ on $\supp\phi$, so $|L_\varepsilon\phi(x)|\le c_{N,s}2^{N+2s}|x|^{-N-2s}\|\phi\|_1$. Thus \eqref{eq:tailtest} holds also for $L_\varepsilon\phi$, uniformly for $0<\varepsilon\le1$, with $C_\phi\le C_{D,N,s}\|\phi\|_{C^2}$. By symmetry of the kernel and Fubini's theorem,
\[
\int_{\RN}L_\varepsilon v\,\phi\dd x=\int_{\RN}vL_\varepsilon\phi\dd x,
\qquad v\in L_{2s},\quad\phi\in C_c^\infty(\RN).
\]
Both double integrals are absolutely convergent for fixed $\varepsilon$, by compact support of $\phi$ and the kernel bounds just established. When $v$ is smooth, local uniform convergence on the left and dominated convergence on the right identify its pointwise principal value with the distribution $Lv$. Since $\eta_\delta$ is even, for every $\phi\in C_c^\infty(\RN)$ we have
\begin{align*}
\langle L(w*\eta_\delta),\phi\rangle
&=\int_{\RN}w(x)(\eta_\delta*L\phi)(x)\dd x\\
&=\int_{\RN}w(x)L(\eta_\delta*\phi)(x)\dd x\\
&=\langle Lw,\eta_\delta*\phi\rangle
=\langle (Lw)*\eta_\delta,\phi\rangle.
\end{align*}
The first equality follows from Fubini's theorem: by \eqref{eq:tailtest} and the comparability of the weights under translations by $|h|\le\delta\le1$, the integral of $|w(x)|\eta_\delta(h)|L\phi(x+h)|$ over $(x,h)\in\RN\times\RN$ is finite. For the second equality, the integrable translation-invariant kernels defining $L_\varepsilon$ give $L_\varepsilon(\eta_\delta*\phi)=\eta_\delta*L_\varepsilon\phi$ by Fubini's theorem. The local uniform convergence established above allows passage to the limit on both sides. The last two equalities use the distributional definitions. In particular, $Lw_\delta=\mu_\delta\ge0$ in distributions, hence everywhere pointwise by continuity of both sides. All the regularization and truncated-kernel arguments above apply to any $w\in L_{2s}$ for $N\ge1$ and $0<s<1$.

\textit{Step 2.} Write $K(x)=d_{N,s}|x|^{-m}$. By \cite[Theorem 2.3]{Bucur}, $LK=\delta_0$ in distributions, where $\delta_0$ is the Dirac mass at the origin. By translation invariance, for every $y\in\RN$ and $\phi\in C_c^\infty(\RN)$,
\[
\int_{\RN}K(x-y)L\phi(x)\dd x=\phi(y).
\]
For $R>0$, let $\mu_R=\mathbf1_{B_R}\mu$ be the restriction of $\mu$ to $B_R$ and set $P_R=\I\mu_R$. Since $\mu_R$ is finite and $m<N$, Tonelli's theorem and local integrability of the kernel give $P_R\in L^1_{\mathrm{loc}}(\RN)$. For $|x|>2R$, we have
\[
0\le P_R(x)\le 2^md_{N,s}\mu(B_R)|x|^{-m}.
\]
Thus $P_R\in L_{2s}$ and $P_R$ tends to zero at infinity. To apply Fubini's theorem, observe that, uniformly in $y\in\RN$,
\[
\int_{\RN}K(x-y)|L\phi(x)|\dd x
\le d_{N,s}\left(\|L\phi\|_\infty\int_{B_1}|z|^{-m}\dd z+\|L\phi\|_1\right)<\infty,
\]
where we split the integral at $|x-y|=1$ and use \eqref{eq:tailtest}. Since $\mu_R$ is finite, the identity for $K$ yields
\[
\int_{\RN}P_R L\phi\dd x
=\int_{B_R}\left(\int_{\RN}K(x-y)L\phi(x)\dd x\right)\dd\mu(y)
=\int_{B_R}\phi\dd\mu.
\]
Consequently, $LP_R=\mu_R$ in distributions.

Set $V_{\delta,R}=(w-P_R)*\eta_\delta$. By Step~1, translation invariance of $L$ and regularization give
\[
LV_{\delta,R}=(\mu-\mu_R)*\eta_\delta\ge0
\]
pointwise in $\RN$. Since $w\ge0$ a.e. and $P_R*\eta_\delta$ tends to zero at infinity by the above decay estimate and compact support of $\eta_\delta$,
\[
\liminf_{|x|\to\infty}V_{\delta,R}(x)\ge0.
\]
If $V_{\delta,R}$ were negative somewhere, it would attain a negative global minimum at some $x_0\in\RN$. At that point,
\[
LV_{\delta,R}(x_0)=c_{N,s}\int_{\RN}\frac{V_{\delta,R}(x_0)-V_{\delta,R}(y)}{|x_0-y|^{N+2s}}\dd y<0.
\]
The integral is absolutely convergent near $x_0$, since $V_{\delta,R}$ is smooth and its gradient vanishes at $x_0$, and at infinity, since $V_{\delta,R}\in L_{2s}$. The integrand is nonpositive and is strictly negative for all sufficiently large $|y|$ by the preceding lower limit. This contradicts $LV_{\delta,R}\ge0$. Hence $V_{\delta,R}\ge0$. Letting $\delta\downarrow0$ and using local $L^1$ convergence, we obtain $P_R\le w$ a.e.

Taking $R\to\infty$ along the positive integers, monotone convergence gives
\[
0\le P:=\I\mu\le w\quad\text{a.e. in }\RN.
\]
In particular, $P\in L_{2s}$ and $P_R\to P$ in $L_{2s}$ by dominated convergence. For any test function $\phi$, \eqref{eq:tailtest} gives
\[
\int_{\RN}P L\phi\dd x=\lim_{R\to\infty}\int_{\RN}P_R L\phi\dd x
=\int_{\RN}\phi\dd\mu,
\]
since $\mu_R$ agrees with $\mu$ on the support of $\phi$ for large $R$. Thus $LP=\mu$. The nonnegative function $w-P\in L_{2s}$ satisfies $L(w-P)=0$ in distributions. By \cite[Theorem 1.3]{CDL}, it is affine; nonnegativity a.e. in $\RN$ forces it to be a constant $c_0\ge0$. This proves $w=P+c_0$ a.e.

Choose $x_1\in\RN$ such that $P(x_1)<\infty$, which is possible since $P\in L_{2s}$. Using $|x_1-y|\le(1+|x_1|)(1+|y|)$, we obtain
\[
\int_{\RN}(1+|y|)^{-m}\dd\mu(y)\le\frac{(1+|x_1|)^m}{d_{N,s}}P(x_1)<\infty.
\]

\textit{Step 3.} To establish the mean limit in \eqref{eq:moment} and for later use, we record a kernel estimate. For every measurable $E\subset B_R(z)$ and $y\in\RN$,
\begin{equation}\label{eq:weakkernel}
\int_E |x-y|^{-m}\dd x\le C|B_R|^{1/\kappa}|E|^{1-1/\kappa}(R+|y-z|)^{-m}.
\end{equation}
The case $|E|=0$ is immediate. If $|E|>0$, put $r=(|E|/|B_1|)^{1/N}$. Splitting the integral at distance $r$ from $y$ and using $N-m=2s$ gives
\[
\int_E|x-y|^{-m}\dd x
\le \int_{B_r(y)}|x-y|^{-m}\dd x+|E|r^{-m}
=\left(1+\frac{N}{2s}\right)|B_1|^{1/\kappa}|E|^{1-1/\kappa}.
\]
Here we used $m/N=1/\kappa$. If $|y-z|\le2R$, this proves \eqref{eq:weakkernel}, since $|B_R|^{1/\kappa}=|B_1|^{1/\kappa}R^m$ and $R+|y-z|\le3R$. If $|y-z|>2R$, then $|x-y|\ge(R+|y-z|)/3$ on $B_R(z)$, and the estimate follows from $|E|\le |B_R|^{1/\kappa}|E|^{1-1/\kappa}$. In both cases we may take $C=3^m(1+N/(2s))$. In particular, taking $E=B_R$ and $z=0$, we get
\begin{equation}\label{eq:kernelmean}
\frac1{|B_R|}\int_{B_R}|x-y|^{-m}\dd x\le C(R+|y|)^{-m}.
\end{equation}
By Tonelli's theorem and \eqref{eq:kernelmean},
\[
0\le\frac1{|B_R|}\int_{B_R}P(x)\dd x\le Cd_{N,s}\int_{\RN}(R+|y|)^{-m}\dd\mu(y)\to0.
\]
Indeed, for $R\ge1$ the integrand is bounded by the integrable weight $(1+|y|)^{-m}$, and tends pointwise to zero since $m>0$. The dominated convergence theorem and $w=P+c_0$ now give the mean limit.

\textit{Step 4.} Assume that $w$ is a supersolution of \eqref{eq:problem}. Suppose that $c_0>0$. Set $E_R=\{x\in B_R:P(x)\le1\}$. By Chebyshev's inequality and the mean limit for $P$,
\[
|B_R\setminus E_R|\le\int_{B_R}P\dd x=o(|B_R|)\qquad(R\to\infty).
\]
Thus $|E_R|\ge |B_R|/2$ for large $R$. On $E_R$, we have $c_0\le w\le c_0+1$ a.e. By continuity and positivity of $f$, $c_f:=\min_{[c_0,c_0+1]}f>0$. By \eqref{eq:dist}, $\mu\ge f(w)\,dx$ as measures; hence
\[
\mu(B_R)\ge\int_{E_R}f(w)\dd x\ge c_f|E_R|\ge c_f|B_R|/2.
\]
On the other hand, the moment condition yields
\[
\mu(B_R)\le(1+R)^m\int_{\RN}(1+|y|)^{-m}\dd\mu(y)=O(R^m),
\]
where the implicit constant may depend on $\mu$. Since $N>m$, these estimates are incompatible. Therefore $c_0=0$. As $w\not\equiv0$, the representation $w=\I\mu$ implies $\mu\ne0$. Choose $R_*\ge1$ such that $\mu(B_{R_*})>0$. Restricting the potential to $B_{R_*}$ gives, a.e.,
\[
w(x)\ge d_{N,s}\mu(B_{R_*})(|x|+R_*)^{-m}
\ge d_{N,s}\mu(B_{R_*})R_*^{-m}(1+|x|)^{-m}.
\]
This proves \eqref{eq:lower} with $c_w=d_{N,s}\mu(B_{R_*})R_*^{-m}>0$.
\end{proof}

The next proposition provides the potential estimates needed for the necessity and existence proofs.

\begin{proposition}\label{prop:potential}
Let $U=\I\mu$ be a positive $C^1$ radially nonincreasing function, where $d\mu=g\,dx$ with $g\ge0$ of class $C^1$ and radial, and $\int_{\RN}(1+|y|)^{-m}\dd\mu(y)<\infty$. Then for every $R>0$,
\begin{equation}\label{eq:annularfinal}
\int_R^\infty\frac{g(r)(-U'(r))}{U(r)^{\kappa+1}}\dd r\le CR^{-2s}U(R)^{1-\kappa}.
\end{equation}
If, in addition, $g$ is compactly supported, then
\begin{equation}\label{eq:massidentity}
\frac m2\int_{\RN}g(x)\dd x\le\int_{\RN}g(x)\frac{-x\cdot\nabla U(x)}{U(x)}\dd x.
\end{equation}
\end{proposition}
\begin{proof}
We first establish a symmetrized identity by regularizing the kernel. A weighted vector field then yields the integral estimate, while a field equal to $x/U(x)$ on the support of the density gives the mass inequality.

\textit{Step 1.} The symmetrization of Riesz-kernel terms with a cutoff vector field of the form $X(x)=x\phi(x)$ also appears in the proof of the Choquard Pohozaev identity in \cite[proof of Proposition 3.1, p.~165]{MVS}. For $X\in C_c^1(\RN;\RN)$ we establish
\begin{equation}\label{eq:sym}
-\int_{\RN}X\cdot\nabla U\dd\mu
=\frac{md_{N,s}}2\iint_{\RN\times\RN}\frac{(X(x)-X(y))\cdot(x-y)}{|x-y|^{m+2}}\dd\mu(x)\dd\mu(y).
\end{equation}
To avoid differentiating the singular kernel directly when $2s\le1$, put
\[
F=gX,\qquad k_\varepsilon(z)=(|z|^2+\varepsilon^2)^{-m/2},\qquad \varepsilon>0.
\]
Since $F\in C_c^1(\RN;\RN)$, integration by parts gives
\[
-\int_{\RN}X\cdot\nabla U\dd\mu=\int_{\RN}U\operatorname{div}F\dd x.
\]
Using $U=\I\mu$ and $0\le k_\varepsilon(z)\le |z|^{-m}$, we can write the last integral as
\[
d_{N,s}\lim_{\varepsilon\downarrow0}\iint_{\RN\times\RN} k_\varepsilon(x-y)\operatorname{div}F(x)\dd x\dd\mu(y).
\]
Indeed, the integral of the dominating function is
\[
\iint |x-y|^{-m}|\operatorname{div}F(x)|\dd x\dd\mu(y)
=d_{N,s}^{-1}\int_{\RN}U|\operatorname{div}F|\dd x<\infty,
\]
because $U$ is continuous and $\operatorname{div}F$ is bounded and compactly supported. For fixed $\varepsilon>0$, integrate by parts in $x$. Since
\[
\nabla_x k_\varepsilon(x-y)=-m\frac{x-y}{(|x-y|^2+\varepsilon^2)^{(m+2)/2}},
\]
the resulting integral, including the factor $d_{N,s}$, is
\[
md_{N,s}\iint\frac{X(x)\cdot(x-y)}{(|x-y|^2+\varepsilon^2)^{(m+2)/2}}\dd\mu(x)\dd\mu(y).
\]
For fixed $\varepsilon$, this integral is absolutely convergent: on bounded sets the regularized kernel is bounded and $\mu$ is locally finite, and for $x\in\supp X$ and $|y|$ sufficiently large its absolute value is bounded by $C_X(1+|y|)^{-m-1}$. The moment assumption therefore controls the tail. Exchanging $x$ and $y$ and averaging, the expression becomes
\[
\frac{md_{N,s}}2\iint\frac{(X(x)-X(y))\cdot(x-y)}{(|x-y|^2+\varepsilon^2)^{(m+2)/2}}\dd\mu(x)\dd\mu(y).
\]
Let $E=\supp X$, write $\mathbf 1_E$ for its indicator function, and let $\Lip(X)$ denote the global Lipschitz constant of $X$. Since $X$ is Lipschitz and vanishes outside $E$, the absolute value of the symmetrized integrand, without its constant factor, is bounded by
\[
\Lip(X)(\mathbf 1_E(x)+\mathbf 1_E(y))|x-y|^{-m}.
\]
Its integral against $\mu\otimes\mu$ is $2d_{N,s}^{-1}\Lip(X)\int_E U\dd\mu<\infty$. The diagonal has zero $\mu\otimes\mu$ measure because $\mu$ has a density. Dominated convergence as $\varepsilon\downarrow0$ proves \eqref{eq:sym}.

\textit{Step 2.} For $r>0$, set
\[
H(r)=d_{N,s}\int_{\RN}(r+|y|)^{-m}\dd\mu(y).
\]
The moment assumption ensures that $H(r)$ is finite, and $H(r)>0$ since $U>0$ implies $\mu\ne0$. For $|x|=r$, the triangle inequality gives $|x-y|\le r+|y|$, hence $H(r)\le U(r)$. Radial monotonicity, Tonelli's theorem and \eqref{eq:kernelmean} yield
\begin{equation}\label{eq:compareH}
H(r)\le U(r)\le\frac1{|B_r|}\int_{B_r}U\dd x\le CH(r).
\end{equation}
Differentiating under the integral gives
\[
-H'(r)=md_{N,s}\int_{\RN}(r+|y|)^{-m-1}\dd\mu(y).
\]
Indeed, for $r$ in a compact interval $[a_0,a_1]\subset(0,\infty)$, the derivative of the integrand is bounded in absolute value by $m(a_0+|y|)^{-m-1}\le C_{a_0,m}(1+|y|)^{-m}$. This is integrable by assumption. The same domination gives continuity of the derivative, and $r\le r+|y|$ yields
\[
0\le-rH'(r)\le mH(r).
\]
Define
\[
W(r)=\frac1{r^NH(r)^{\kappa+1}},\qquad r>0.
\]
Using $m\kappa=N$, we obtain
\[
\frac{rW'(r)}{W(r)}=-N-(\kappa+1)\frac{rH'(r)}{H(r)}\in[-N,m].
\]
In particular, $|rW'(r)|\le NW(r)$ since $m<N$. Integrating the logarithmic derivative between two positive radii $r,t$ gives
\begin{equation}\label{eq:weightcomp}
|\log W(t)-\log W(r)|\le N|\log(t/r)|.
\end{equation}
Thus $W(t)$ and $W(r)$ are comparable with constants depending only on $N$ whenever $1/2\le t/r\le2$.

Fix $T>R>0$. Choose a smooth nondecreasing function $\theta:\mathbb R\to[0,1]$, equal to zero on $(-\infty,2/3]$ and equal to one on $[1,\infty)$. For $r>0$, put
\[
\psi(r)=\theta(r/R)\theta(T/r).
\]
Then $0\le\psi\le1$, $\psi=1$ on $[R,T]$, and $\supp\psi\subset(R/2,2T)$. Moreover,
\[
r\psi'(r)=\frac rR\theta'(r/R)\theta(T/r)
-\frac Tr\theta(r/R)\theta'(T/r).
\]
Since $\theta'$ vanishes outside $[2/3,1]$, it follows that $r|\psi'(r)|\le2\|\theta'\|_\infty$, independently of $R,T$. Define $X(x)=xW(|x|)\psi(|x|)$ for $x\ne0$, and $X(0)=0$. Since $X$ vanishes near zero and outside a bounded annulus, $X\in C_c^1(\RN;\RN)$. Let $E=\supp X$ and set
\[
V(x)=\begin{cases}W(|x|),&x\in E,\\0,&x\notin E.\end{cases}
\]
We claim that
\begin{equation}\label{eq:weightedX}
|X(x)-X(y)|\le C|x-y|(V(x)+V(y)),\qquad x,y\in\RN,
\end{equation}
where $C$ is independent of $R,T$ and $\mu$.

If both points lie outside $E$, the left-hand side is zero. Otherwise, put $r_*=\max\{|x|,|y|\}>0$. When $|x-y|\ge r_*/2$, the inequality $|X(z)|\le |z|V(z)$ gives
\[
|X(x)-X(y)|\le r_*(V(x)+V(y))\le2|x-y|(V(x)+V(y)).
\]
When $|x-y|<r_*/2$, every point $z$ of the segment joining $x$ and $y$ satisfies $r_*/2<|z|\le r_*$. The lower bound follows by measuring the distance to an endpoint of radius $r_*$, and the upper bound follows from convexity of the Euclidean norm. For $z\ne0$, differentiating the expression for $X$ gives
\[
\|DX(z)\|\le W(|z|)+|z|\,|W'(|z|)|+|z|W(|z|)|\psi'(|z|)|\le CW(|z|),
\]
where the norm of the matrix $DX(z)$ is its Euclidean operator norm. Choose an endpoint $z_0\in E$. Both $|z|$ and $|z_0|$ belong to $(r_*/2,r_*]$, so \eqref{eq:weightcomp} implies $W(|z|)\le 2^NW(|z_0|)$. Integrating $DX$ along the segment gives
\[
|X(x)-X(y)|\le C|x-y|W(|z_0|)\le C|x-y|(V(x)+V(y)).
\]

Substituting \eqref{eq:weightedX} into the symmetrized identity \eqref{eq:sym} and using symmetry of the double integral, we find
\[
\begin{aligned}
-\int_{\RN}X\cdot\nabla U\dd\mu
&\le Cd_{N,s}\iint\frac{V(x)+V(y)}{|x-y|^m}\dd\mu(x)\dd\mu(y)\\
&\le C\int_E W(|x|)U(x)\dd\mu(x).
\end{aligned}
\]
All the integrals on the right are finite: $E$ is compact and avoids the origin, $W$ and $U$ are bounded there, and $\mu$ is locally finite. On the other hand, using $-U'\ge0$ and $\psi=1$ on $[R,T]$, polar coordinates give
\[
\begin{aligned}
-\int_{\RN}X\cdot\nabla U\dd\mu
&=\omega_{N-1}\int_0^\infty r^NW(r)\psi(r)g(r)(-U'(r))\dd r\\
&\ge\omega_{N-1}\int_R^T\frac{g(r)(-U'(r))}{H(r)^{\kappa+1}}\dd r\\
&\ge\omega_{N-1}\int_R^T\frac{g(r)(-U'(r))}{U(r)^{\kappa+1}}\dd r,
\end{aligned}
\]
where the last inequality follows from $H\le U$. Put $M(r)=\mu(B_r)$, so that $M'(r)=\omega_{N-1}r^{N-1}g(r)$. Combining the two bounds and using $U\le CH$ in \eqref{eq:compareH}, we obtain
\[
\begin{aligned}
\int_R^T\frac{g(r)(-U'(r))}{U(r)^{\kappa+1}}\dd r
&\le C\int_{R/2<|x|<2T}\frac{\dd\mu(x)}{|x|^NH(|x|)^\kappa}\\
&=C\int_{R/2}^{2T}\frac{M'(r)}{(r^mH(r))^\kappa}\dd r,
\end{aligned}
\]
where we used polar coordinates and $m\kappa=N$.

Put $D=R^mH(R)>0$. For $r\ge R/2$ and $y\in\RN$, we have
\[
\frac r{r+|y|}\ge \frac R{R+2|y|}\ge\frac12\frac R{R+|y|}.
\]
Integrating the $m$th power of this inequality against $d_{N,s}\,d\mu(y)$ yields $r^mH(r)\ge2^{-m}D$. Also, restricting the integral for $H(r)$ to $B_r$, where $r+|y|\le2r$, gives $r^mH(r)\ge d_{N,s}2^{-m}M(r)$. Consequently,
\[
r^mH(r)\ge c(D+M(r))\qquad(r\ge R/2),
\]
with $c=2^{-m-1}\min\{1,d_{N,s}\}>0$. Inserting this lower bound into the preceding integral estimate gives
\[
\begin{aligned}
\int_R^T\frac{g(r)(-U'(r))}{U(r)^{\kappa+1}}\dd r
&\le C\int_{R/2}^{2T}\frac{M'(r)}{(D+M(r))^\kappa}\dd r\\
&=\frac{C}{\kappa-1}\big[(D+M(R/2))^{1-\kappa}
-(D+M(2T))^{1-\kappa}\big]\\
&\le\frac{C}{\kappa-1}D^{1-\kappa}.
\end{aligned}
\]
Here the equality uses the chain rule, and the last bound follows from $M\ge0$ and $\kappa>1$. All constants are independent of $T$. By \eqref{eq:compareH}, $H(R)\ge C^{-1}U(R)$, so
\[
D^{1-\kappa}\le C R^{m(1-\kappa)}U(R)^{1-\kappa}=C R^{-2s}U(R)^{1-\kappa}.
\]
Letting $T\to\infty$ and applying monotone convergence to the nonnegative integrand proves \eqref{eq:annularfinal}. The constants involve only $N,m,\kappa,d_{N,s},2s$ and the fixed cutoff; no factor $c_{N,s}^{-1}$ occurs.

\textit{Step 3.} Suppose $g$ has compact support. Since $U$ is positive and $C^1$, we may choose $X\in C_c^1(\RN;\RN)$ equal to $x/U(x)$ on a neighborhood of $\supp g$. For $x,y\in\supp g$, we have
\begin{align*}
\left(\frac{x}{U(x)}-\frac{y}{U(y)}\right)\cdot(x-y)
&=\frac12\left(\frac1{U(x)}+\frac1{U(y)}\right)|x-y|^2\\
&\quad+\frac12\left(\frac1{U(x)}-\frac1{U(y)}\right)(|x|^2-|y|^2).
\end{align*}
The second term is nonnegative: if $|x|\ge|y|$, then $U(x)\le U(y)$, and the reverse inequalities hold if $|x|\le|y|$. Substituting the lower bound given by the first term into \eqref{eq:sym}, we obtain
\[
\begin{aligned}
-\int_{\RN}\frac{x\cdot\nabla U}{U}g\dd x
&\ge\frac{md_{N,s}}4\iint\frac{U(x)^{-1}+U(y)^{-1}}{|x-y|^m}g(x)g(y)\dd x\dd y\\
&=\frac m2\int_{\RN}\frac{\I g(x)}{U(x)}g(x)\dd x
=\frac m2\int_{\RN}g(x)\dd x.
\end{aligned}
\]
Here we used symmetry of the double integral and $\I g=U$. This proves \eqref{eq:massidentity}.
\end{proof}

We next reduce the study of arbitrary supersolutions to radially nonincreasing ones by identifying a canonical minorant.

\begin{proposition}\label{prop:reduction}
Let $u$ be a supersolution of \eqref{eq:problem} and fix $z\in\RN$. Define
\[
U(x)=\operatorname*{ess\,inf}_{y\in B_{|x-z|}(z)}u(y),\qquad x\ne z.
\]
Then $U$ is a supersolution, positive and continuous on $\RN\setminus\{z\}$, with a nonincreasing radial profile about $z$, and $U\le u$ a.e. In particular, if $u\ge a$ a.e.\ in $B_R(z)$ for some $R,a>0$, then $U\ge a$ a.e.\ in $B_R(z)$. The value at $z$ may be chosen arbitrarily in $[0,\infty)$.
\end{proposition}
\begin{proof}
By translation invariance, we may assume $z=0$. Stability under minima and one-sided reflections allows us to identify the radial envelope by minimization in $L_{2s}$. The Riesz representation then excludes jumps of its radial profile.

\textit{Step 1.} We give a common proof of stability under minima (cf. \cite[Theorem 1.1]{KKP} for homogeneous equations) and one-sided reflections in the distributional semilinear setting.

Fix $e\in\mathbb S^{N-1}$ and $a>0$, and denote by $x^a$ the reflection of $x$ in the hyperplane $\{x\cdot e=a\}$:
\[
H=H_a=\{x:x\cdot e>a\},\qquad x^a=x-2(x\cdot e-a)e.
\]
For a function $v$, write $v^a(x)=v(x^a)$, with the direction $e$ understood. The transformation is
\[
T_Hu(x)=\begin{cases}\min\{u(x),u(x^a)\},&x\in H,\\ u(x),&x\notin H.\end{cases}
\]
A fixed reflection preserves $L_{2s}$ up to equivalence of norms: it is an orthogonal reflection followed by a translation by $2ae$, so $1+|x^a|^{N+2s}$ and $1+|x|^{N+2s}$ are comparable, with constants depending on $a,N,s$. The operator $L$ is invariant under reflections, as follows by changing variables in its kernel formula on test functions and then using the distributional definition. Thus $u^a$ is also a supersolution.

Let $v_1,v_2$ be two supersolutions and consider the following two cases: $E=\RN$ with arbitrary $v_1,v_2$, or $E=H$ with $v_2=v_1^a$. In either case put
\[
v(x)=\begin{cases}\min\{v_1(x),v_2(x)\},&x\in E,\\v_1(x),&x\notin E.\end{cases}
\]
By Lemma~\ref{lem:riesz}, both functions are positive a.e.; hence $0<v\le v_1$ a.e.\ and $v\in L_{2s}$. Also, with $g_i=f(v_i)$ for $i=1,2$, we have $0\le f(v)\le g_1+g_2\in L^1_{\mathrm{loc}}(\RN)$.

Using the mollifiers of Lemma~\ref{lem:riesz}, set
\[
v_{i,\delta}=v_i*\eta_\delta,\qquad h_{i,\delta}=g_i*\eta_\delta,\qquad
\alpha_\delta=\mathbf1_E\mathbf1_{\{v_{1,\delta}>v_{2,\delta}\}}.
\]
The distributional inequalities give $Lv_{i,\delta}\ge h_{i,\delta}$ pointwise. Define the corresponding minimum by
\[
V_\delta=(1-\alpha_\delta)v_{1,\delta}+\alpha_\delta v_{2,\delta}.
\]
We use the truncated operators $L_\varepsilon$ and kernels $K_\varepsilon$ introduced in the proof of Lemma~\ref{lem:riesz}. At a point $x$ where $\alpha_\delta(x)=0$, we have $V_\delta(x)=v_{1,\delta}(x)$ and $V_\delta\le v_{1,\delta}$ everywhere, so
\[
L_\varepsilon V_\delta(x)\ge L_\varepsilon v_{1,\delta}(x).
\]
If $\alpha_\delta(x)=1$ and $E=\RN$, the same argument with $v_{2,\delta}$ gives $L_\varepsilon V_\delta(x)\ge L_\varepsilon v_{2,\delta}(x)$.

It remains to prove this latter inequality when $E=H$ and $\alpha_\delta(x)=1$. In this case, the radiality of $\eta_\delta$ gives $v_{2,\delta}=v_{1,\delta}^a$. Write $d_\delta=v_{1,\delta}-v_{2,\delta}$, with $d^+=\max(d,0)$ and $d^-=\max(-d,0)$. For $y\in H$,
\[
v_{2,\delta}(y)-V_\delta(y)=d_\delta^-(y),\qquad
v_{2,\delta}(y^a)-V_\delta(y^a)=d_\delta(y).
\]
Since $V_\delta(x)=v_{2,\delta}(x)$, splitting the integral into $H$ and its reflected half-space yields
\begin{align*}
&L_\varepsilon V_\delta(x)-L_\varepsilon v_{2,\delta}(x)\\
&\quad=c_{N,s}\int_H\big[d_\delta^-(y)\big(K_\varepsilon(x-y)-K_\varepsilon(x-y^a)\big)
+d_\delta^+(y)K_\varepsilon(x-y^a)\big]\dd y\ge0.
\end{align*}
Indeed, for $x,y\in H$,
\[
|x-y^a|^2-|x-y|^2=4(x\cdot e-a)(y\cdot e-a)>0,
\]
and $K_\varepsilon$ is radially nonincreasing. Consequently, in both cases $E=\RN$ and $E=H$,
\[
L_\varepsilon V_\delta\ge(1-\alpha_\delta)L_\varepsilon v_{1,\delta}+\alpha_\delta L_\varepsilon v_{2,\delta}.
\]
For fixed $\delta$, test this inequality against a nonnegative $\phi\in C_c^\infty(\RN)$. By the symmetry identity for $L_\varepsilon$, the left-hand side becomes $\int_{\RN}V_\delta L_\varepsilon\phi\dd x$. The truncated-kernel properties proved in Lemma~\ref{lem:riesz} ensure local uniform convergence of $L_\varepsilon v_{i,\delta}$ and the uniform bound \eqref{eq:tailtest} for $L_\varepsilon\phi$. Since $V_\delta\in L_{2s}$, dominated convergence as $\varepsilon\downarrow0$ gives
\[
LV_\delta\ge(1-\alpha_\delta)h_{1,\delta}+\alpha_\delta h_{2,\delta}
\quad\text{in distributions}.
\]

We next let $\delta\downarrow0$. The Lipschitz property of the minimum in its two arguments gives
\[
|V_\delta-v|\le |v_{1,\delta}-v_1|+|v_{2,\delta}-v_2|.
\]
Thus $V_\delta\to v$ in $L_{2s}$. Along a subsequence, both $v_{i,\delta}\to v_i$ a.e. Set $\alpha=\mathbf1_E\mathbf1_{\{v_1>v_2\}}$. Since $f(v)=(1-\alpha)g_1+\alpha g_2$, we have
\begin{align*}
&\big|(1-\alpha_\delta)h_{1,\delta}+\alpha_\delta h_{2,\delta}-f(v)\big|\\
&\qquad\le |h_{1,\delta}-g_1|+|h_{2,\delta}-g_2|+|\alpha_\delta-\alpha|\,|g_2-g_1|.
\end{align*}
The first two terms tend to zero in $L^1_{\mathrm{loc}}(\RN)$. The last term tends to zero a.e.: the selected branch stabilizes wherever $v_1\ne v_2$, and $g_1=g_2$ wherever $v_1=v_2$. Its absolute value is bounded by the locally integrable function $g_1+g_2$. Dominated convergence gives convergence to zero in $L^1_{\mathrm{loc}}(\RN)$. Passing to the limit in the distributional inequality by \eqref{eq:tailtest}, we obtain $Lv\ge f(v)$.

\textit{Step 2.} For $r>0$, write $U(r)=\operatorname*{ess\,inf}_{B_r}u$. This number is finite by local integrability of $u$. By \eqref{eq:lower},
\[
U(r)\ge c_u(1+r)^{-m}>0.
\]
The profile is nonincreasing because the balls are nested. It is also left-continuous: if $r_j\uparrow r$, then $B_r=\bigcup_j B_{r_j}$, so
\[
U(r)=\inf_j U(r_j)=\lim_{j\to\infty}U(r_j).
\]
Here the first equality follows from the definition of essential infimum and countable unions of null sets.

We claim that $U\le u$ a.e. For each positive rational radius $R$, $u(x)\ge U(R)$ for a.e.\ $x\in B_R$. Removing the union of the corresponding countably many null sets, these inequalities hold simultaneously whenever $R>|x|$. For $x\ne0$, let rational radii $R\downarrow |x|$. Then $u(x)\ge U(|x|+)$, and hence $u(x)\ge U(|x|)$ at all radii of continuity of the profile. A monotone function has at most countably many discontinuities; the corresponding spheres have Lebesgue measure zero. This proves the claim.

Consider the nonempty set
\[
\mathcal S=\{w:\ w\text{ is a supersolution of \eqref{eq:problem} and }U\le w\le u\text{ a.e.}\},
\qquad d=\inf_{w\in\mathcal S}\|w\|_{L_{2s}}.
\]
Choose $(w_j)\subset\mathcal S$ with $\|w_j\|_{L_{2s}}\to d$. By Step 1, the functions
\[
v_j=\min\{w_1,\ldots,w_j\}
\]
belong to $\mathcal S$. Since $U\le v_{j+1}\le v_j\le u$ a.e., they decrease a.e.\ to a function $v$. Dominated convergence gives $v_j\to v$ in $L_{2s}$. For every nonnegative test function $\phi$, continuity and nonnegativity of $f$ and Fatou's lemma yield
\[
\int_{\RN}f(v)\phi\dd x\le\liminf_{j\to\infty}\int_{\RN}f(v_j)\phi\dd x
\le\int_{\RN}vL\phi\dd x.
\]
The last integral is finite by \eqref{eq:tailtest}. Taking test functions that are at least one on any prescribed compact set shows that $f(v)\in L^1_{\mathrm{loc}}(\RN)$. As $v\ge U>0$ a.e., we have $v\in\mathcal S$. Moreover, $d\le\|v_j\|_{L_{2s}}\le\|w_j\|_{L_{2s}}$, so $\|v\|_{L_{2s}}=d$.

We use minimality to prove radial monotonicity. For every half-space $H=H_a$ as in Step 1, with its associated direction $e$, the identity
\[
|x|^2-|x^a|^2=4a(x\cdot e-a)>0\qquad(x\in H)
\]
implies $U(x^a)\ge U(x)$ a.e.\ in $H$. Hence $U\le T_Hv\le v\le u$ a.e.\ and, by Step 1, $T_Hv\in\mathcal S$. Minimality gives
\[
d\le\|T_Hv\|_{L_{2s}}\le\|v\|_{L_{2s}}=d.
\]
Since both functions are nonnegative and $T_Hv\le v$, equality of their weighted norms gives
\[
\int_{\RN}\frac{v(x)-T_Hv(x)}{1+|x|^{N+2s}}\dd x=0.
\]
The weight is strictly positive, so $T_Hv=v$ a.e. In particular, for each admissible half-space $H$,
\[
v(x)\le v(x^a)\quad\text{for a.e. }x\in H.
\]

To obtain a radial representative, let $v_\delta=v*\eta_\delta$, with the radially nonincreasing mollifier from Lemma~\ref{lem:riesz}. Splitting the convolution into the two reflected half-spaces gives, for every $x\in H$,
\[
v_\delta(x)-v_\delta(x^a)=\int_H[v(y)-v(y^a)][\eta_\delta(x-y)-\eta_\delta(x-y^a)]\dd y\le0.
\]
The first factor is nonpositive a.e., and the second nonnegative by Step 1. The pointwise conclusion for each $H$ avoids the need for a common exceptional set. If $|x|>|y|$, reflection in the perpendicular bisector of $[x,y]$ maps $x$ to $y$. Its outward half-space contains $x$ and has positive offset $(|x|^2-|y|^2)/(2|x-y|)$. Thus $v_\delta(x)\le v_\delta(y)$. For equal radii, continuity and approximation from larger radii give equality. Consequently, $v_\delta$ is radially nonincreasing. Choose a subsequence converging to $v$ a.e.\ by local $L^1$ convergence. By Fubini in polar coordinates, for almost every $r>0$ the radial values $v_\delta(r)$ converge to the value of $v(r\theta)$ for almost every $\theta\in\mathbb S^{N-1}$. The limiting values are nonincreasing on a set of radii of full measure and extend by one-sided limits to a nonincreasing profile on $(0,\infty)$. This gives a radially nonincreasing representative of $v$.

Since $v\le u$ a.e.\ and $v$ is radially nonincreasing, for every $r>0$,
\[
u(x)\ge v(x)\ge v(r)\qquad\text{for a.e. }x\in B_r.
\]
Taking the essential infimum gives $U(r)\ge v(r)$. The reverse inequality holds a.e.\ by $v\in\mathcal S$. Thus $U=v$ a.e.\ and $U$ is a supersolution.

\textit{Step 3.} By Lemma~\ref{lem:riesz}, $U=P:=\I\mu$ a.e., where $\mu=LU\ge0$. The potential $P$ is lower semicontinuous by Fatou's lemma applied to the nonnegative kernel, with the value $+\infty$ on the diagonal. Suppose that the nonincreasing profile has a jump at $r_0>0$, with
\[
A_-=U(r_0-)>U(r_0+)=A_+.
\]
These one-sided limits are finite by monotonicity and finiteness at positive radii. Fix a unit vector $e$ and set $x_0=r_0e$. Choose points $x_j\to x_0$ with $|x_j|>r_0$ and $P(x_j)=U(x_j)$; such points exist because this equality holds a.e. Then $P(x_j)\to A_+$, and lower semicontinuity gives $P(x_0)\le A_+<\infty$. In particular, $\mu(\{x_0\})=0$.

For $0<\varepsilon<r_0/3$, set $x_\varepsilon=(r_0-2\varepsilon)e$. If $x\in B_\varepsilon(x_\varepsilon)$, then $r_0-3\varepsilon<|x|<r_0-\varepsilon$. Radial monotonicity gives
\[
U(r_0-\varepsilon)\le U(x)\le U(r_0-3\varepsilon).
\]
Both bounds tend to $A_-$ as $\varepsilon\downarrow0$, so
\[
\lim_{\varepsilon\downarrow0}\frac1{|B_\varepsilon|}\int_{B_\varepsilon(x_\varepsilon)}U(x)\dd x=A_-.
\]
On the other hand, the translated estimate \eqref{eq:kernelmean} gives, for $y\ne x_0$,
\begin{align*}
\frac1{|B_\varepsilon|}\int_{B_\varepsilon(x_\varepsilon)}|x-y|^{-m}\dd x
&\le C(\varepsilon+|x_\varepsilon-y|)^{-m}\\
&\le C|x_0-y|^{-m}.
\end{align*}
The second inequality follows from $|x_0-y|\le2\varepsilon+|x_\varepsilon-y|\le2(\varepsilon+|x_\varepsilon-y|)$. The last majorant is integrable against $\mu$ because $P(x_0)<\infty$. For every $y\ne x_0$, the averaged kernel tends to $|x_0-y|^{-m}$ by continuity of the kernel near $x_0$ and $B_\varepsilon(x_\varepsilon)\subset B_{3\varepsilon}(x_0)$. Therefore Tonelli's theorem and dominated convergence give
\[
\lim_{\varepsilon\downarrow0}\frac1{|B_\varepsilon|}\int_{B_\varepsilon(x_\varepsilon)}P(x)\dd x=P(x_0).
\]
Since $P=U$ a.e., we conclude that $A_-=P(x_0)\le A_+$, a contradiction. Left-continuity from Step 2 now gives continuity of $U$ at every positive radius. The lower bound on each ball follows from the definition of $U$.
\end{proof}

\Needspace{9\baselineskip}
\section{Nonexistence and universal estimates}

\subsection{The case \texorpdfstring{$N\le2s$}{N <= 2s}}

\begin{proof}[Proof of Theorem~\ref{thm:main}(i)]
Since $0<s<1$ and $N$ is a positive integer, the condition $N\le2s$ implies $N=1$ and $1/2\le s<1$. Suppose that a supersolution $u$ exists. By \eqref{eq:dist}, the distribution $\mu=Lu$ is a positive Radon measure satisfying $\mu\ge f(u)\,dx$. Since $u$ is nonzero on a set of positive measure and $f(t)>0$ for $t>0$, we have $\mu\ne0$.

With the mollifier of Lemma~\ref{lem:riesz}, Step 1 (valid also for $N\le2s$), set $w_\delta=u*\eta_\delta$. Then
\[
w_\delta\in C^\infty(\mathbb R)\cap L_{2s},\qquad w_\delta\ge0,\qquad Lw_\delta=\mu*\eta_\delta\ge0
\]
pointwise in $\mathbb R$. In dimension one, the operator $\mathcal I_1^+$ of \cite{BGT} is $-L$ up to a positive normalizing factor. Its admissibility condition is precisely $w_\delta\in L_{2s}$ in this dimension. Moreover, the pointwise inequality $\mathcal I_1^+w_\delta\le0$ implies the viscosity supersolution inequality in \cite[Definition~2.1]{BGT}: when a smooth test function touches $w_\delta$ from below, replacing $w_\delta$ by this test function in the local part of the integral can only decrease the value of $\mathcal I_1^+$.

Since $w_\delta$ is bounded from below, \cite[Theorem~4.1(i)]{BGT} implies that $w_\delta$ is constant. Therefore
\[
\mu*\eta_\delta=Lw_\delta=0.
\]
Letting $\delta\downarrow0$ in distributions gives $\mu=0$, a contradiction.
\end{proof}

\Needspace{7\baselineskip}
\subsection{The necessary integral estimate}
\begin{proof}[Necessity in Theorem~\ref{thm:main}(ii) and the bound \eqref{eq:localbound}]
Assume $N>2s$ and let $u$ be a supersolution. Fix a center $z\in\RN$. By translation invariance we may take $z=0$. By Proposition~\ref{prop:reduction}, the function
\[
U(x)=\operatorname*{ess\,inf}_{B_{|x|}}u,\qquad x\ne0,
\]
is a positive radially nonincreasing supersolution, continuous away from the origin. By Lemma~\ref{lem:riesz},
\[
U=\I\mu\text{ a.e.},\qquad \mu=LU\ge f(U)\,dx.
\]
With the mollifier of Lemma~\ref{lem:riesz}, set
\[
U_\delta=U*\eta_\delta,\qquad g_\delta=\mu*\eta_\delta,\qquad h_\delta=f(U)*\eta_\delta.
\]
By Tonelli's theorem and translation invariance of the Riesz kernel,
\[
U_\delta=(\I\mu)*\eta_\delta=\I g_\delta.
\]
The identity holds everywhere because $U\in L^1_{\mathrm{loc}}(\RN)$ and $\eta_\delta$ is smooth and compactly supported. Convolving the measure inequality $\mu\ge f(U)\,dx$ gives $g_\delta\ge h_\delta$ everywhere. All three mollifications are smooth and radial, since $U$ and $f(U)$ are radial and $LU$ is invariant under rotations. Also, $U_\delta$ is positive and radially nonincreasing by the reflection formula in Step 2 of Proposition~\ref{prop:reduction}. Since $U_\delta(0)$ is finite, we have
\[
\int_{\RN}(1+|y|)^{-m}g_\delta(y)\dd y
\le\int_{\RN}|y|^{-m}g_\delta(y)\dd y
=\frac{U_\delta(0)}{d_{N,s}}<\infty.
\]
Thus all the assumptions of Proposition~\ref{prop:potential} are satisfied, and \eqref{eq:annularfinal} gives, for every $R>0$,
\begin{equation}\label{eq:smoothed}
\int_R^\infty\frac{g_\delta(r)(-U_\delta'(r))}{U_\delta(r)^{\kappa+1}}\dd r\le CR^{-2s}U_\delta(R)^{1-\kappa}.
\end{equation}
Fix $T>R$. For $\delta<R/2$, all values entering the convolutions at radii in $[R,T]$ lie in a fixed compact annulus away from zero (we may also take $\delta<1$). On this annulus, $U$ and $f(U)$ are uniformly continuous. Therefore
\[
U_\delta\to U,\qquad h_\delta\to f(U),\qquad f(U_\delta)\to f(U)
\]
uniformly on $[R,T]$, the last convergence following from continuity of $f$ on a compact interval containing the relevant values. Since $U$ is positive and continuous on $[R,T]$ and $f(t)>0$ for $t>0$, we have $\min_{[R,T]}f(U)>0$. In particular, $f(U_\delta)$ is bounded away from zero on $[R,T]$ for small $\delta$, and
\[
\frac{h_\delta}{f(U_\delta)}\longrightarrow1\quad\text{uniformly on }[R,T].
\]
Hence for any $\varepsilon\in(0,1)$ and all sufficiently small $\delta>0$,
\[
g_\delta\ge h_\delta\ge(1-\varepsilon)f(U_\delta)\quad\text{on }[R,T].
\]
Since $-U_\delta'\ge0$, inequality \eqref{eq:smoothed} implies
\[
(1-\varepsilon)\int_R^T\frac{f(U_\delta)(-U_\delta')}{U_\delta^{\kappa+1}}\dd r
\le CR^{-2s}U_\delta(R)^{1-\kappa}.
\]
By the chain rule for a primitive of $t\mapsto f(t)t^{-\kappa-1}$ on $(0,\infty)$,
\[
\int_R^T\frac{f(U_\delta)(-U_\delta')}{U_\delta^{\kappa+1}}\dd r
=\int_{U_\delta(T)}^{U_\delta(R)}\frac{f(t)}{t^{\kappa+1}}\dd t.
\]
This identity remains valid if $U_\delta$ is constant on some intervals. Since $U(T)>0$ and $U_\delta\to U$ uniformly on $[R,T]$, the endpoints stay in a compact subinterval of $(0,\infty)$ where the integrand is continuous. Letting $\delta\downarrow0$ and then $\varepsilon\downarrow0$, we obtain
\[
\int_{U(T)}^{U(R)}\frac{f(t)}{t^{\kappa+1}}\dd t\le CR^{-2s}U(R)^{1-\kappa}.
\]
By radial monotonicity and \eqref{eq:moment}, with $c_0=0$,
\[
0<U(T)\le\frac1{|B_T|}\int_{B_T}U\dd x\longrightarrow0\qquad(T\to\infty).
\]
Letting $T\to\infty$ by monotone convergence in the last integral inequality gives
\[
R^{2s}U(R)^{\kappa-1}J_s(U(R))\le C_{N,s}.
\]
Since $U(R)>0$, this implies $J_s(1)<\infty$ by the independence of the upper endpoint in \eqref{eq:Js}. This proves necessity in Theorem~\ref{thm:main}(ii).

Finally, if $u\ge a$ a.e.\ in $B_R$, the definition of $U$ gives $U(R)=\operatorname*{ess\,inf}_{B_R}u\ge a$. Since $Q(t)=t^{\kappa-1}J_s(t)$ is increasing, we conclude that
\[
R^{2s}Q(a)\le R^{2s}Q(U(R))\le C_{N,s}.
\]
This proves \eqref{eq:localbound}.

For fixed $N\ge3$ and $s\in[s_0,1)$, $s_0>0$, the constants in the estimate are uniform. Indeed, $m=N-2s$ stays in a compact subinterval of $(0,N)$, and $\kappa$, $\kappa-1$, $d_{N,s}$, and $2s$ are bounded above and away from zero. In particular,
\[
d_{N,s}\longrightarrow\frac{\Gamma((N-2)/2)}{4\pi^{N/2}}>0\qquad(s\uparrow1).
\]
The kernel bound has constant $3^m(1+N/(2s))$. By Step~2 of Proposition~\ref{prop:potential}, all remaining factors are uniformly bounded and no reciprocal of $c_{N,s}\to0$ is involved. The geometric reduction and limiting arguments introduce no new quantitative constant, proving the uniformity in \eqref{eq:localbound}.
\end{proof}

\Needspace{8\baselineskip}
\subsection{Local integrability estimates}
\begin{proof}[Completion of the proof of Corollary~\ref{cor:main}]
Fix a supersolution $u$, a center $z\in\RN$ and $R>0$. By Lemma~\ref{lem:riesz}, $u=\I\mu$ a.e., where $\mu=Lu$ is a nonzero positive measure. Set $a=\operatorname*{ess\,inf}_{B_R(z)}u$. By \eqref{eq:lower}, $a>0$, and local integrability of $u$ gives $a<\infty$. Applying \eqref{eq:localbound} and using the monotonicity of $Q$, we obtain
\begin{equation}\label{eq:infbound}
a\le Q^{-1}(C_{N,s}R^{-2s}).
\end{equation}
For every measurable $E\subset B_R(z)$, the kernel estimate \eqref{eq:weakkernel} and Tonelli's theorem give
\[
\int_Eu(x)\dd x\le K_{N,s}|B_R|^{1/\kappa}|E|^{1-1/\kappa}
 d_{N,s}\int_{\RN}(R+|y-z|)^{-m}\dd\mu(y),
\]
where $K_{N,s}=3^m(1+N/(2s))$. For each $\xi\in B_R(z)$, the triangle inequality gives $|\xi-y|\le R+|y-z|$. Hence, using the representation of $u$, we have
\[
d_{N,s}\int_{\RN}(R+|y-z|)^{-m}\dd\mu(y)\le u(\xi)
\quad\text{for a.e. }\xi\in B_R(z).
\]
Taking the essential infimum over $\xi\in B_R(z)$, we conclude that
\[
\int_Eu(x)\dd x\le K_{N,s}a|B_R|^{1/\kappa}|E|^{1-1/\kappa}.
\]
For $t>0$, let $E_t=\{x\in B_R(z):u(x)>t\}$. If $|E_t|>0$, then $t|E_t|\le\int_{E_t}u$, so dividing by $|E_t|^{1-1/\kappa}$ gives $t|E_t|^{1/\kappa}\le K_{N,s}a|B_R|^{1/\kappa}$. Taking the $\kappa$-th power and using $|E_t|\le|B_R|$, we deduce, with $D=K_{N,s}a$,
\begin{equation}\label{eq:distribution}
\frac{|E_t|}{|B_R|}\le\min\{1,(D/t)^\kappa\}\qquad(t>0).
\end{equation}
This also holds if $|E_t|=0$. Taking the supremum over $t>0$ gives the endpoint weak Harnack inequality in Corollary~\ref{cor:main}:
\[
|B_R|^{-1/\kappa}\|u\|_{L^{\kappa,\infty}(B_R(z))}\le K_{N,s}a.
\]
Combining \eqref{eq:distribution} with \eqref{eq:infbound} proves \eqref{eq:weak}.

Next, for $0<q<\kappa$, the identity $u(x)^q=q\int_0^{u(x)}t^{q-1}\dd t$ and Tonelli's theorem give the layer-cake formula. Applying \eqref{eq:distribution},
\begin{align*}
\frac1{|B_R|}\int_{B_R(z)}u^q\dd x
&=q\int_0^\infty t^{q-1}\frac{|E_t|}{|B_R|}\dd t\\
&\le q\int_0^Dt^{q-1}\dd t+qD^\kappa\int_D^\infty t^{q-\kappa-1}\dd t\\
&=D^q+\frac{q}{\kappa-q}D^q=\frac{\kappa}{\kappa-q}D^q.
\end{align*}
Both integrals converge because $0<q<\kappa$. Taking the $q$-th root gives
\[
\left(\frac1{|B_R|}\int_{B_R(z)}u^q\dd x\right)^{1/q}
\le\left(\frac{\kappa}{\kappa-q}\right)^{1/q}K_{N,s}a.
\]
By \eqref{eq:infbound}, this proves \eqref{eq:Lq} and local $L^q$ integrability. Finally, the normalized weak quasi-norm and the means tend uniformly to zero because $Q^{-1}(C_{N,s}R^{-2s})\to0$. The explicit expression for $K_{N,s}$ gives its asserted uniformity in $s$.
\end{proof}

\Needspace{10\baselineskip}
\section{Construction of supersolutions}
Throughout this section, we assume $N>2s$ and $J_s(1)<\infty$.

\subsection{Regularity and radial monotonicity}
Let $\rho,\chi\in C_c^\infty(\RN)$ be nonnegative, $\rho\not\equiv0$, $\lambda\ge0$, and $F\in C^\infty(\mathbb R)$ be nonnegative, bounded and globally Lipschitz. We consider
\begin{equation}\label{eq:fixedU}
U=\I(\rho+\lambda\chi F(U)).
\end{equation}

The following lemma provides the regularity required for the potential estimates and the moving-plane argument.

\begin{lemma}\label{lem:regularity}
Every bounded continuous solution $U$ of \eqref{eq:fixedU} is positive, belongs to $C^{1,s}(\RN)$, and tends to zero at infinity. Moreover, $g:=\rho+\lambda\chi F(U)$ belongs to $C_c^1(\RN)$ and $LU=g$ holds both in distributions and pointwise in the principal-value sense.
\end{lemma}
\begin{proof}
First, set $g=\rho+\lambda\chi F(U)$ and choose $D>0$ such that $\supp\rho\cup\supp\chi\subset B_D$. Then $g$ is continuous, bounded, nonnegative, nonzero and supported in $B_D$, so $U=\I g>0$. For $|x|>2D$ and $y\in\supp g$, $|x-y|\ge|x|/2$, so
\[
0<U(x)\le 2^md_{N,s}|x|^{-m}\int_{\RN}g\dd x\longrightarrow0\qquad(|x|\to\infty).
\]
By the fundamental-solution calculation in Lemma~\ref{lem:riesz}, $LU=g$ in distributions.

Next, we prove global Lipschitz continuity directly. For $\xi\in\RN$ and a function $v$, write
\[
\Delta_\xi v(x)=v(x+\xi)-v(x).
\]
By the definition of $g$,
\begin{align*}
\Delta_\xi g(x)
={}&\Delta_\xi\rho(x)+\lambda\Delta_\xi\chi(x)F(U(x+\xi))\\
&+\lambda\chi(x)\big(F(U(x+\xi))-F(U(x))\big).
\end{align*}
The mean value theorem applied to $\rho$, $\chi$ and $F$ gives
\[
\|\Delta_\xi g\|_\infty\le C_0|\xi|+C_1\|\Delta_\xi U\|_\infty,
\]
where
\begin{align*}
C_0&=\|\nabla\rho\|_\infty+\lambda\|F\|_\infty\|\nabla\chi\|_\infty,\\
C_1&=\lambda\|\chi\|_\infty\|F'\|_\infty.
\end{align*}
Choose $\theta\in C_c^\infty(B_2)$ such that $0\le\theta\le1$ and $\theta=1$ in $B_1$. For $\varepsilon>0$, decompose the Riesz kernel $K(x)=d_{N,s}|x|^{-m}$ as
\[
K=K_\varepsilon^{(1)}+K_\varepsilon^{(2)},\qquad
K_\varepsilon^{(1)}(x)=\theta(x/\varepsilon)K(x),\qquad
K_\varepsilon^{(2)}(x)=(1-\theta(x/\varepsilon))K(x).
\]
Since $m<N$, polar coordinates give
\[
\|K_\varepsilon^{(1)}\|_1
\le d_{N,s}\int_{B_{2\varepsilon}}|x|^{-m}\dd x
=\frac{d_{N,s}\omega_{N-1}}{2s}(2\varepsilon)^{2s}\longrightarrow0
\qquad(\varepsilon\downarrow0).
\]
The second kernel, extended by zero near the origin, is smooth with bounded gradient: it vanishes on $B_\varepsilon$, is smooth on the transition annulus, and outside $B_{2\varepsilon}$ its gradient is that of $K$, of magnitude $md_{N,s}|x|^{-m-1}$.

Using $U=K*g$, we transfer the translation to the density in the first convolution and to the kernel in the second. A change of variables gives
\[
\Delta_\xi U=K_\varepsilon^{(1)}*\Delta_\xi g
+(\Delta_\xi K_\varepsilon^{(2)})*g.
\]
All these convolutions are absolutely convergent, since $K_\varepsilon^{(1)}\in L^1$, $g$ is bounded and integrable, and $K_\varepsilon^{(2)}$ is bounded. Consequently,
\begin{align*}
\|K_\varepsilon^{(1)}*\Delta_\xi g\|_\infty
&\le\|K_\varepsilon^{(1)}\|_1\|\Delta_\xi g\|_\infty,\\
\|(\Delta_\xi K_\varepsilon^{(2)})*g\|_\infty
&\le\|\nabla K_\varepsilon^{(2)}\|_\infty\|g\|_1|\xi|,
\end{align*}
where the second inequality follows from the mean value theorem. Combining these bounds, we find
\begin{align*}
\|\Delta_\xi U\|_\infty
&\le C_1\|K_\varepsilon^{(1)}\|_1\|\Delta_\xi U\|_\infty+C_\varepsilon|\xi|,\\
C_\varepsilon&=C_0\|K_\varepsilon^{(1)}\|_1+\|\nabla K_\varepsilon^{(2)}\|_\infty\|g\|_1.
\end{align*}
Choose $\varepsilon>0$, independently of $\xi$, sufficiently small that $C_1\|K_\varepsilon^{(1)}\|_1\le1/2$. Since $U$ is bounded, we may absorb the first term on the right to obtain
\[
\|\Delta_\xi U\|_\infty\le2C_\varepsilon|\xi|\qquad(\xi\in\RN).
\]
Thus $U$ is globally Lipschitz. The constant may depend on the coefficients of the auxiliary equation and on $\|F'\|_\infty$; no uniform bound in these quantities is required here.

Then the estimate for $\Delta_\xi g$ shows that $g$ is also globally Lipschitz. Boundedness of $g$ therefore gives $g\in C^{0,1-s}(\RN)$ (use Lipschitz continuity for distances at most one and boundedness for larger distances). Since $(1-s)+2s=1+s\in(1,2)$, the Schauder estimate \cite[Proposition 2.8]{S} yields $U\in C^{1,s}(\RN)$. For the distributional equation, one may apply this estimate to $U*\eta_\delta$ and $g*\eta_\delta$: their $L^\infty$ and $C^{0,1-s}$ bounds, respectively, are uniform in $\delta$. Local uniform convergence of the mollifications of $U$ and local compactness of their uniformly bounded, equi-H\"older gradients yield the same $C^{1,s}$ bound for $U$, by passing to the limit in the gradient differences. The chain rule then gives $g\in C_c^1(\RN)$.

Finally, the Riesz integral converges absolutely everywhere (split at $|x-y|=1$). Since $g$ is continuous, \cite[Proposition 7.1, p.~46]{K} gives $LU=g$ pointwise in the principal-value sense, with our sign convention.
\end{proof}

The next lemma establishes radial symmetry and strict decrease without requiring monotonicity of $F$.

\begin{lemma}\label{lem:symmetry}
Assume that $\rho$ and $\chi$ in \eqref{eq:fixedU} are radially nonincreasing. Then every bounded continuous solution $U$ of \eqref{eq:fixedU} is radial and strictly decreasing in $|x|$.
\end{lemma}
\begin{proof}
By Lemma~\ref{lem:regularity}, $LU=\rho+\lambda\chi F(U)$ holds pointwise, and $U(x)\to0$ as $|x|\to\infty$. Choose $D>0$ such that $\supp\chi\subset B_D$. We use the moving-plane method in the spirit of \cite{CLL}. Fix $e\in\mathbb S^{N-1}$, and let $H_a$ and $x^a$ be as in Proposition~\ref{prop:reduction}. For $a>0$, put $w_a(x)=U(x^a)-U(x)$. Reflection invariance and linearity of $L$ ensure that its pointwise principal value exists. For $x\in H_a$, we have $|x^a|<|x|$. By radial monotonicity of $\rho,\chi$ and nonnegativity of $F$,
\begin{align*}
Lw_a(x)
={}&\rho(x^a)-\rho(x)+\lambda[\chi(x^a)-\chi(x)]F(U(x^a))\\
&+\lambda\chi(x)[F(U(x^a))-F(U(x))]\\
\ge{}&\lambda\chi(x)[F(U(x^a))-F(U(x))].
\end{align*}
In particular, at every $x\in H_a$ with $w_a(x)\le0$, the Lipschitz continuity of $F$ gives
\[
Lw_a(x)\ge\lambda\chi(x)\|F'\|_\infty w_a(x).
\]
No sign condition on $F'$ is needed.

We record a comparison formula at a minimum, also needed in Section~4.3. Let $w$ be bounded and continuous, antisymmetric across the reflecting plane, and let $x_0\in H_a$ be a minimum point of $w$ on $H_a$ at which $Lw(x_0)$ exists in the principal-value sense. Write $k=w(x_0)$ and, for $y\in H_a$,
\[
K_1(y)=|x_0-y|^{-N-2s},\qquad K_2(y)=|x_0-y^a|^{-N-2s}.
\]
For $0<\varepsilon<x_0\cdot e-a$, the ball $B_\varepsilon(x_0)$ is contained in $H_a$. Let $L^{\mathrm{pv}}_\varepsilon w(x_0)$ denote the integral defining $Lw(x_0)$ restricted to $|x_0-y|>\varepsilon$, including its normalization $c_{N,s}$. Splitting the truncated singular integral over the two half-spaces and using $w(y^a)=-w(y)$ gives
\begin{align*}
\frac{L^{\mathrm{pv}}_\varepsilon w(x_0)}{c_{N,s}}
&=\int_{H_a\setminus B_\varepsilon(x_0)}(k-w(y))(K_1-K_2)\dd y\\
&\quad+2k\int_{H_a}K_2\dd y
+\int_{B_\varepsilon(x_0)}(w(y)-k)K_2\dd y.
\end{align*}
The last integral tends to zero because $w$ is bounded and $K_2$ is bounded near $x_0$. Since $k-w\le0$ and $K_1>K_2$ in $H_a$ by the reflected-distance identity in Proposition~\ref{prop:reduction}, monotone convergence for the negative of the first integrand and existence of the principal value give
\begin{equation}\label{eq:reflectionmin}
\begin{aligned}
\frac{Lw(x_0)}{c_{N,s}}
&=\int_{H_a}(k-w(y))(K_1-K_2)\dd y+2k\int_{H_a}K_2\dd y\\
&\le 2k\int_{H_a}K_2\dd y.
\end{aligned}
\end{equation}
In particular, if $k=0$ and $Lw(x_0)\ge0$, the first integral vanishes; positivity of $K_1-K_2$ and continuity then force $w\equiv0$ in $H_a$, and hence in $\RN$ by antisymmetry. This conclusion does not require differentiability of $w$.

First, suppose that $w_a$ is negative somewhere in $H_a$. Since $w_a=0$ on $\partial H_a$ and $w_a$ tends to zero at infinity (also $|x^a|\to\infty$ as $|x|\to\infty$ for fixed $a$), it attains a negative minimum at some $x_0\in H_a$. Write $k=w_a(x_0)<0$ and $d=x_0\cdot e-a>0$. The change of variables $z=y^a$, followed by $z=x_0+d\xi$, gives
\[
\int_{H_a}K_2\dd y
=\int_{\{z\cdot e<a\}}|x_0-z|^{-N-2s}\dd z
=d^{-2s}\int_{\{\xi\cdot e<-1\}}|\xi|^{-N-2s}\dd\xi.
\]
The last integral is finite and positive, since the domain stays away from the origin and the kernel is integrable at infinity. It is independent of $e$ by rotation invariance. Thus, by \eqref{eq:reflectionmin}, $Lw_a(x_0)\le c_*d^{-2s}k$, where
\[
c_*=2c_{N,s}\int_{\{\xi\cdot e<-1\}}|\xi|^{-N-2s}\dd\xi>0
\]
depends only on $N,s$. Combining this upper bound with the lower bound for $Lw_a(x_0)$ and dividing by $k<0$ reverses the inequality, giving
\begin{equation}\label{eq:negmin}
\lambda\chi(x_0)\|F'\|_\infty\ge c_*d^{-2s}.
\end{equation}
Put $L_*=\lambda\|\chi\|_\infty\|F'\|_\infty$. If $L_*=0$, \eqref{eq:negmin} excludes negative minima for every $a>0$. Otherwise, since $\chi$ vanishes outside $B_D$, every negative minimum satisfies
\[
x_0\in B_D,\qquad x_0\cdot e-a\ge d_*:=\left(\frac{c_*}{L_*}\right)^{1/(2s)}>0.
\]

Next, suppose $w_a\ge0$ in $H_a$ and $w_a(x_0)=0$ at some interior point. The lower bound above gives $Lw_a(x_0)\ge0$. The zero-minimum consequence of \eqref{eq:reflectionmin} then yields $w_a\equiv0$ on $\RN$. Substituting $U(x^a)=U(x)$ into the equation for $w_a$ gives, for $x\in H_a$,
\[
0=\rho(x^a)-\rho(x)+\lambda[\chi(x^a)-\chi(x)]F(U(x)).
\]
Both terms on the right are nonnegative. In particular, $\rho(x^a)=\rho(x)$ in $H_a$, and hence everywhere by reflection. Since $\rho$ is radial, it is also invariant under reflection across $\{x\cdot e=0\}$. The composition of these two reflections is the translation by $2ae$. Thus $\rho(x+2ae)=\rho(x)$ for all $x\in\RN$. Iterating this equality and using compact support gives $\rho\equiv0$, contrary to our assumptions. We conclude that $w_a\ge0$ in $H_a$ implies $w_a>0$ in $H_a$ for every $a>0$.

Finally, let
\[
\mathcal A=\{a>0:w_a\ge0\text{ in }H_a\}.
\]
By the localization of negative minima, $[D,\infty)\subset\mathcal A$. If $a_j\in\mathcal A$ and $a_j\to a>0$, then for each fixed $x\in H_a$ we have $x\in H_{a_j}$ for all sufficiently large $j$. Since $x^{a_j}\to x^a$, continuity of $U$ gives $w_a(x)=\lim_j w_{a_j}(x)\ge0$. Hence $\mathcal A$ is relatively closed.

For relative openness, fix $a\in\mathcal A$. By the preceding argument, $w_a>0$ throughout $H_a$. If $L_*=0$, negative minima are already excluded for all $a>0$, so assume $L_*>0$. For $a'>0$ with $|a'-a|<d_*/2$, any negative minimum of $w_{a'}$ must belong to the compact set
\[
E_a=\overline{B_D}\cap\{x:x\cdot e\ge a+d_*/2\},
\]
since its distance to the plane at $a'$ is at least $d_*$ by \eqref{eq:negmin}. If $E_a$ is empty, there is no such minimum. Otherwise $E_a\subset H_a$, so $\min_{E_a}w_a>0$. Moreover, $|x^{a'}-x^a|=2|a'-a|$, and the reflected points for $x\in E_a$ and $a'$ close to $a$ lie in a fixed compact set. Uniform continuity of $U$ on that set therefore gives $w_{a'}\to w_a$ uniformly on $E_a$ as $a'\to a$. Consequently $w_{a'}>0$ on $E_a$ for all $a'$ sufficiently close to $a$, excluding a negative minimum. Thus $\mathcal A$ is relatively open. By connectedness, $\mathcal A=(0,\infty)$, and we have proved
\[
U(x^a)>U(x)\qquad(a>0,\ x\in H_a).
\]

As in Step 2 of Proposition~\ref{prop:reduction}, reflection in the perpendicular bisector of $[x,y]$ gives $U(x)<U(y)$ whenever $|x|>|y|$, and continuity gives equality at equal radii. Hence $U$ is radial and strictly decreasing in $|x|$.
\end{proof}

\Needspace{7\baselineskip}
\subsection{Fixed point construction}
\begin{proof}[Construction for Theorem~\ref{thm:main}(ii)]
Fix $A>0$. We approximate $f$ from below and solve auxiliary integral equations with compactly supported densities. The mass inequality in Proposition~\ref{prop:potential} excludes a prescribed boundary mass, so a fixed point obtained under a mass constraint solves the unmodified auxiliary equation. Uniform mass and supremum bounds then permit passage to the limit in the Riesz potential.

\textit{Step 1. Smooth approximation.} Choose a nonzero, nonnegative, radially nonincreasing $\rho\in C_c^\infty(B_1)$ and put $h=\I\rho$. The potential is bounded and continuous by local integrability of the kernel and compact support of $\rho$ (derivatives can be transferred to $\rho$). Lemmas~\ref{lem:regularity} and \ref{lem:symmetry}, with $\lambda=0$, give positivity, radial monotonicity and decay at infinity. Multiplying $\rho$ and $h$ by the same positive constant, we may assume that $h(0)=A/2$. Set $M_0=\int_{\RN}\rho\dd x>0$; then $0<h\le A/2$.

Let $\varepsilon_j\downarrow0$ with $2\varepsilon_j<A$. Choose $\theta_j\in C_c^\infty((\varepsilon_j,2A))$ with $0\le\theta_j\le1$ and $\theta_j=1$ on $[2\varepsilon_j,A]$. Since $f$ is continuous and positive on $[\varepsilon_j,2A]$, we can choose $e_j\in(0,1/j)$ with $2e_j<\min_{[\varepsilon_j,2A]}f$. By the Weierstrass approximation theorem, there is a polynomial $\Pi_j$ such that
\[
\sup_{[\varepsilon_j,2A]}|\Pi_j-f|\le e_j.
\]
Define $F_j=\theta_j(\Pi_j-e_j)$ on $\mathbb R$. The choice of $e_j$ and the approximation property give
\[
0<f(t)-2e_j\le \Pi_j(t)-e_j\le f(t),\qquad t\in[\varepsilon_j,2A].
\]
Multiplication by $0\le\theta_j\le1$ gives $0\le F_j\le f$ on this interval. Outside it, $F_j=0$. Thus $F_j\in C_c^\infty(\mathbb R)$ is nonnegative and vanishes near zero, with $F_j(t)\le f(t)$ for all $t\ge0$. Since $\theta_j=1$ on $[2\varepsilon_j,A]$, the error there is at most $2e_j$. On $[0,2\varepsilon_j]$ it is at most $\max_{[0,2\varepsilon_j]}f$. Consequently,
\[
\sup_{[0,A]}|F_j-f|\le\max\{2e_j,\max_{[0,2\varepsilon_j]}f\}\longrightarrow0,
\]
where we used continuity of $f$ at zero and $f(0)=0$. Finally, integrating $F_j\le f$ against the positive weight $t^{-\kappa-1}$ gives the uniform integral bound. With $B=\max_{[0,2A]}f$, we have
\begin{equation}\label{eq:approx}
\|F_j\|_\infty\le B,\qquad F_j\to f\text{ uniformly on }[0,A],\qquad
\int_0^A\frac{F_j(t)}{t^{\kappa+1}}\dd t\le J_s(A).
\end{equation}
Choose a radially nonincreasing $\chi\in C_c^\infty(\RN)$ with $0\le\chi\le1$, $\chi=1$ in $B_1$ and $\chi=0$ outside $B_2$. For $R\ge1$, put $\chi_R(x)=\chi(x/R)$ and consider the auxiliary equation
\begin{equation}\label{eq:homotopy}
U=\I g,\qquad g=\rho+\tau\lambda\chi_R F_j(U),\qquad 0\le\tau\le1,
\end{equation}
where $\lambda>0$ will be chosen independently of $j,R,\tau$. Every bounded continuous solution satisfies $U\ge h$, since $g-\rho\ge0$. Lemmas~\ref{lem:regularity} and \ref{lem:symmetry}, applied with $F=F_j$, $\chi=\chi_R$ and coefficient $\tau\lambda$, give $U\in C^{1,s}(\RN)$, radial monotonicity and decay to zero at infinity, with $g$ nonnegative, radial and in $C_c^1(\RN)$.

\textit{Step 2. A priori estimates.} Let $U$ be a bounded continuous solution of \eqref{eq:homotopy}, and set $M=\int_{\RN}g\dd x$. We claim that if $U\le A$, then
\begin{equation}\label{eq:massbound}
\frac m2 M\le C_0+C_2\lambda M^\kappa J_s(A),
\end{equation}
where $C_0$ depends on $\rho,h,A$ and $C_2$ only on $N,s$. Indeed, the comparison \eqref{eq:compareH} gives, for $r>0$,
\[
U(r)\le CH(r)\le CMr^{-m},\qquad H(r)=d_{N,s}\int_{\RN}(r+|y|)^{-m}g(y)\dd y.
\]
Using $m\kappa=N$ and $U(r)>0$, we obtain
\[
r^N\le CM^\kappa U(r)^{-\kappa}.
\]
All hypotheses of Proposition~\ref{prop:potential} are satisfied, including compact support of $g$. Applying \eqref{eq:massidentity} and using $\tau\chi_R\le1$ and $-U'\ge0$, we obtain
\[
\frac m2 M\le \int_{\RN}\rho\frac{-x\cdot\nabla U}{U}\dd x
+\lambda\omega_{N-1}\int_0^\infty r^NF_j(U(r))\frac{-U'(r)}{U(r)}\dd r.
\]
Since $\rho$ is supported in $B_1$ and $r^N\le1$ for $0\le r\le1$, the first term satisfies
\begin{align*}
\int_{\RN}\rho\frac{-x\cdot\nabla U}{U}\dd x
&=\omega_{N-1}\int_0^1 r^N\rho(r)\frac{-U'(r)}{U(r)}\dd r\\
&\le\omega_{N-1}\|\rho\|_\infty\int_0^1\frac{-U'(r)}{U(r)}\dd r\\
&=\omega_{N-1}\|\rho\|_\infty\log\frac{U(0)}{U(1)}\\
&\le\omega_{N-1}\|\rho\|_\infty\log\frac{A}{h(1)}=:C_0,
\end{align*}
where the equality follows from $U\in C^1$ and $U>0$, and the last inequality uses $h\le U\le A$. In particular $C_0$ is finite and independent of $j,R,\tau,\lambda$.
For the second term, the estimate for $r^N$ and \eqref{eq:approx} give
\begin{align*}
\int_0^\infty r^NF_j(U(r))\frac{-U'(r)}{U(r)}\dd r
&\le CM^\kappa\int_0^\infty\frac{F_j(U(r))}{U(r)^{\kappa+1}}(-U'(r))\dd r\\
&=CM^\kappa\int_0^{U(0)}\frac{F_j(t)}{t^{\kappa+1}}\dd t
\le CM^\kappa J_s(A).
\end{align*}
The equality follows by applying the chain rule to a primitive of $F_j(t)t^{-\kappa-1}$ on $[0,\infty)$ (the integrand extends continuously by zero at $t=0$), first on $[0,T]$ and then letting $T\to\infty$, since $U(T)\to0$. It does not require strict radial decrease. Together these estimates give \eqref{eq:massbound}, uniformly in $j,R,\tau,\lambda$ and in the derivatives of $F_j$.

Since $\kappa>1$, \eqref{eq:massbound} does not bound the mass of every solution. We use it instead to exclude a prescribed mass at the boundary of the fixed point constraint. Fix $M_*>M_0$ such that $C_0<mM_*/4$. For a solution of \eqref{eq:homotopy} with $M\le M_*$, write $\zeta=g-\rho$. Then $U=h+\I\zeta$, $0\le\zeta\le\lambda B$ and $\|\zeta\|_1\le M_*$. For every nonnegative $\zeta\in L^1(\RN)\cap L^\infty(\RN)$, we have
\begin{equation}\label{eq:interpolation}
\|\I\zeta\|_\infty\le C_1\|\zeta\|_\infty^{m/N}\|\zeta\|_1^{2s/N}.
\end{equation}
Indeed, for any $x\in\RN$ and $d>0$, split the potential into the ball $B_d(x)$ and its complement. On the first region bound $\zeta$ by $\|\zeta\|_\infty$ and use $\int_{B_d}|y|^{-m}\dd y=\omega_{N-1}d^{2s}/(2s)$. On the second use $|x-y|^{-m}\le d^{-m}$. This yields
\[
\I\zeta(x)\le C(\|\zeta\|_\infty d^{2s}+\|\zeta\|_1d^{-m}).
\]
For $\zeta\not\equiv0$, both norms are positive. Taking $d=(\|\zeta\|_1/\|\zeta\|_\infty)^{1/N}$ makes both terms on the right equal to $\|\zeta\|_\infty^{m/N}\|\zeta\|_1^{2s/N}$, since $m+2s=N$. Taking the supremum over $x$ proves \eqref{eq:interpolation}. The case $\zeta=0$ is immediate. Choose $\lambda>0$ sufficiently small that
\begin{equation}\label{eq:lambda}
C_1(\lambda B)^{m/N}M_*^{2s/N}<A/2,
\qquad C_2\lambda M_*^\kappa J_s(A)<\frac m4 M_*.
\end{equation}
This is possible since $m/N>0$, $J_s(A)<\infty$ and the other quantities are independent of $\lambda$. For every solution of \eqref{eq:homotopy} with $M\le M_*$, \eqref{eq:interpolation} and the first inequality in \eqref{eq:lambda} give
\[
\|U\|_\infty\le A/2+C_1(\lambda B)^{m/N}M_*^{2s/N}<A.
\]
If $M=M_*$, \eqref{eq:massbound} therefore applies and gives
\[
\frac m2 M_*\le C_0+C_2\lambda M_*^\kappa J_s(A)<\frac m2 M_*,
\]
a contradiction. Thus no bounded continuous solution of \eqref{eq:homotopy} has mass $M_*$, for any $j,R,\tau$.

\textit{Step 3. The Schauder fixed point argument.} We first record the equicontinuity of potentials with densities uniformly bounded in $L^1\cap L^\infty$. For $g\in L^1(\RN)\cap L^\infty(\RN)$, use the decomposition $K=K_\varepsilon^{(1)}+K_\varepsilon^{(2)}$ from the proof of Lemma~\ref{lem:regularity}. Transferring the translation to $g$ in the first convolution and to $K_\varepsilon^{(2)}$ in the second, as in that proof, gives
\begin{align*}
\|\I g(\cdot+\xi)-\I g\|_\infty
&\le 2\|K_\varepsilon^{(1)}\|_1\|g\|_\infty\\
&\quad+\|\nabla K_\varepsilon^{(2)}\|_\infty\|g\|_1|\xi|.
\end{align*}
By Lemma~\ref{lem:regularity}, $\|K_\varepsilon^{(1)}\|_1\to0$ as $\varepsilon\downarrow0$ and $\|\nabla K_\varepsilon^{(2)}\|_\infty<\infty$ for each $\varepsilon>0$. For a family of densities bounded in both norms, one first takes $\varepsilon$ small so that the first term is uniformly small, and then $|\xi|$ small so that the second term is uniformly small. Thus their potentials have a common modulus of continuity on $\RN$; in particular each such potential is continuous.

Fix $j,R$ and set $D=M_*-M_0>0$. Let $E=C_{\mathrm{rad}}(\overline{B_{2R}})$ be the Banach space of continuous radial functions on the closed ball, equipped with the uniform norm. Consider the nonempty closed bounded convex set
\[
\mathcal K=\left\{\zeta\in E:\ 0\le\zeta\le\lambda B,\quad\int_{B_{2R}}\zeta\dd x\le D\right\}.
\]
Both constraints are preserved by convex combinations and uniform limits. Extend each $\zeta\in\mathcal K$ by zero outside $B_{2R}$; the preceding estimate ensures continuity of its potential even if the extension is discontinuous on the boundary. Define on $\overline{B_{2R}}$ the map $T$ and its mass-constrained modification $\widetilde T$ by
\[
T(\zeta)=\lambda\chi_R F_j(h+\I\zeta),\qquad
\widetilde T(\zeta)=\frac{D}{\max\{D,\int_{B_{2R}}T(\zeta)\dd x\}}T(\zeta).
\]
The scalar factor enforces the mass constraint. The potential preserves radial symmetry by rotational invariance. Write $S(\zeta)=\int_{B_{2R}}T(\zeta)\dd x\ge0$. The scalar factor in the definition of $\widetilde T$ lies in $(0,1]$, so
\[
0\le\widetilde T(\zeta)\le T(\zeta)\le\lambda B,
\qquad \int_{B_{2R}}\widetilde T(\zeta)\dd x
=\frac{D S(\zeta)}{\max\{D,S(\zeta)\}}\le D.
\]
Hence $\widetilde T(\mathcal K)\subset\mathcal K$.

We verify continuity and compactness. For $\zeta_1,\zeta_2\in\mathcal K$, local integrability of the kernel gives
\[
\|\I(\zeta_1-\zeta_2)\|_{L^\infty(B_{2R})}
\le d_{N,s}\|\zeta_1-\zeta_2\|_\infty\int_{B_{4R}}|y|^{-m}\dd y.
\]
Since $F_j$ is globally Lipschitz and $0\le\chi_R\le1$, we obtain
\[
\|T(\zeta_1)-T(\zeta_2)\|_\infty\le C_R\lambda\|F_j'\|_\infty\|\zeta_1-\zeta_2\|_\infty.
\]
Moreover, $|S(\zeta_1)-S(\zeta_2)|\le |B_{2R}|\|T(\zeta_1)-T(\zeta_2)\|_\infty$. Continuity of $t\mapsto D/\max\{D,t\}$ on $[0,\infty)$ gives continuity of $\widetilde T$.

Apply the equicontinuity estimate at the beginning of this step to $g=\rho+\zeta$, whose mass is at most $M_*$ and whose supremum is at most $\|\rho\|_\infty+\lambda B$. Writing $V_\zeta=h+\I\zeta$, we obtain a common modulus of continuity for all $V_\zeta$, independent of $\zeta$ and $R$. For fixed $j,R$ and $x,y\in\overline{B_{2R}}$, we have
\begin{align*}
|T(\zeta)(x)-T(\zeta)(y)|
&\le\lambda B|\chi_R(x)-\chi_R(y)|\\
&\quad+\lambda\|F_j'\|_\infty|V_\zeta(x)-V_\zeta(y)|.
\end{align*}
The right-hand side tends to zero with $|x-y|$, uniformly for $\zeta\in\mathcal K$. The same modulus works for $\widetilde T$ because its scalar factor is independent of $x,y$ and at most one. Since $\widetilde T(\mathcal K)$ is bounded by $\lambda B$ and the radial subspace is closed, Arzel\`a--Ascoli gives relative compactness in $E$.

The Schauder fixed point theorem \cite{LS} now yields $\zeta\in\mathcal K$ with $\zeta=\widetilde T(\zeta)=\tau T(\zeta)$, where
\[
\tau=\frac{D}{\max\{D,\int_{B_{2R}}T(\zeta)\dd x\}}\in(0,1].
\]
In particular $\zeta=0$ on $\partial B_{2R}$, since $\chi_R=0$ there. Its extension by zero is continuous, and $U=h+\I\zeta$ is bounded and continuous by \eqref{eq:interpolation} and the preceding continuity estimate. The fixed point equation then gives \eqref{eq:homotopy} on all of $\RN$. If $\tau<1$, then $S(\zeta)>D$ and $\tau=D/S(\zeta)$. Integrating the fixed point equation $\zeta=\tau T(\zeta)$ gives
\[
\int_{B_{2R}}\zeta\dd x=\tau S(\zeta)=D,
\qquad \int_{\RN}(\rho+\zeta)\dd x=M_0+D=M_*.
\]
By Step 2 this mass is impossible. Thus $\tau=1$ and, since $\zeta\in\mathcal K$, the same exclusion yields $\int_{B_{2R}}\zeta\dd x<D$: the mass constraint is inactive. We have obtained a solution $U_{j,R}$ of the unmodified auxiliary equation satisfying
\begin{equation}\label{eq:uniform}
\begin{gathered}
U_{j,R}=\I g_{j,R},\qquad g_{j,R}=\rho+\lambda\chi_R F_j(U_{j,R}),\\
h\le U_{j,R}\le A,\qquad \int_{\RN}g_{j,R}\dd x\le M_*.
\end{gathered}
\end{equation}
The bounds follow from $\zeta\in\mathcal K$ and Step 2; radial monotonicity follows from Lemma~\ref{lem:symmetry}.

\textit{Step 4. Passage to the limit and scaling.} Choose $R_j\to\infty$ and write $U_j=U_{j,R_j}$ and $g_j=g_{j,R_j}$. By \eqref{eq:uniform},
\[
h\le U_j\le A,\qquad \|g_j\|_1\le M_*,\qquad 0\le g_j\le \|\rho\|_\infty+\lambda B.
\]
The kernel decomposition estimate in Step 3 gives uniform equicontinuity of $U_j$. The Arzel\`a--Ascoli theorem and a diagonal extraction on increasing balls yield, along a subsequence, $U_j\to U$ locally uniformly on $\RN$. The limit is continuous, radially nonincreasing and satisfies $h\le U\le A$. On each compact set $K$, we have $\chi_{R_j}=1$ for large $j$. Moreover,
\[
\|F_j(U_j)-f(U)\|_{L^\infty(K)}\le\|F_j-f\|_{L^\infty([0,A])}
+\|f(U_j)-f(U)\|_{L^\infty(K)}\to0,
\]
by \eqref{eq:approx} and uniform continuity of $f$ on $[0,A]$. Hence $g_j\to g:=\rho+\lambda f(U)$ locally uniformly. Fatou's lemma gives $\int_{\RN}g\dd x\le M_*$, and $g$ is continuous, nonnegative and bounded by $\|\rho\|_\infty+\lambda B$.

We now pass directly to the limit in the potential representation in \eqref{eq:uniform}. Fix $R>0$ and $S>2R$. For $x\in B_R$, splitting the integral gives
\begin{align*}
|U_j(x)-\I g(x)|
&\le d_{N,s}\int_{B_S}|x-y|^{-m}|g_j(y)-g(y)|\dd y\\
&\quad+d_{N,s}\int_{\RN\setminus B_S}|x-y|^{-m}(g_j(y)+g(y))\dd y.
\end{align*}
Since $B_S-x\subset B_{S+R}$, the first integral (without $d_{N,s}$) is at most
\[
\|g_j-g\|_{L^\infty(B_S)}\int_{B_{S+R}}|y|^{-m}\dd y
=\frac{\omega_{N-1}}{2s}(S+R)^{2s}\|g_j-g\|_{L^\infty(B_S)}.
\]
This tends to zero as $j\to\infty$ for fixed $S$. On the second region, $|x-y|\ge S-R$. The mass bounds for $g_j$ and $g$ give
\[
\int_{\RN\setminus B_S}|x-y|^{-m}(g_j(y)+g(y))\dd y
\le (S-R)^{-m}(\|g_j\|_1+\|g\|_1)\le 2M_*(S-R)^{-m}.
\]
Therefore,
\[
\limsup_{j\to\infty}\|U_j-\I g\|_{L^\infty(B_R)}
\le 2d_{N,s}M_*(S-R)^{-m}.
\]
Letting $S\to\infty$, and using $m>0$, shows that $U_j\to\I g$ uniformly on $B_R$ (the potential is continuous by Step 3). Since $R>0$ is arbitrary and $U_j\to U$ locally uniformly, we obtain
\begin{equation}\label{eq:limitU}
U=\I g=\I(\rho+\lambda f(U))\quad\text{on }\RN.
\end{equation}

Finally, put $\sigma=\lambda^{-1/(2s)}$, $u(x)=U(\sigma x)$ and $\rho_A(x)=\lambda^{-1}\rho(\sigma x)$. Changing variables $y=\sigma z$ in \eqref{eq:limitU}, and using $N-m=2s$ and $\sigma^{2s}=\lambda^{-1}$, we find
\begin{align*}
u(x)&=d_{N,s}\int_{\RN}|\sigma x-y|^{-m}g(y)\dd y\\
&=d_{N,s}\int_{\RN}|x-z|^{-m}\sigma^{2s}g(\sigma z)\dd z\\
&=\I(\rho_A+f(u))(x).
\end{align*}
Set $g_A=\rho_A+f(u)=\lambda^{-1}g(\sigma\,\cdot)$. By spatial scaling, $g_A\in C(\RN)\cap L^1(\RN)\cap L^\infty(\RN)$. The fundamental-solution calculation in Lemma~\ref{lem:riesz} applies to $g_A\,dx$ as well: its mass is finite, and Fubini is justified by $\int_{\RN}u|L\varphi|\dd x\le A\|L\varphi\|_1<\infty$. Thus $Lu=g_A=f(u)+\rho_A$ in distributions. Scaling preserves positivity, continuity, radial monotonicity and the bound $u\le A$; boundedness gives $u\in L_{2s}$. The source $\rho_A$ is nonzero, smooth, compactly supported, nonnegative and radially nonincreasing. This proves \eqref{eq:potential} in distributions.
\end{proof}

\Needspace{7\baselineskip}
\subsection{Regularity, strict decrease and asymptotics}
\begin{proof}[Completion of the proof of Theorem~\ref{thm:main}(ii) and Corollary~\ref{cor:qualitative}]
Let $u$ and $g_A=\rho_A+f(u)$ be as constructed in Section~4.2, so that $u=\I g_A$ by \eqref{eq:potential}.

First, by \eqref{eq:interpolation}, the Riesz potential of $g_A$ converges absolutely at every point. Hence \cite[Proposition 7.1, p.~46]{K} gives $Lu(x)=g_A(x)$ for every $x\in\RN$ in the principal-value sense. In particular, $Lu=f(u)$ outside any ball containing $\supp\rho_A$.

Let $W_t(z)=(4\pi t)^{-N/2}e^{-|z|^2/(4t)}$ be the heat kernel. The change of variables $v=|z|^2/(4t)$ yields, for $z\ne0$,
\[
\frac1{\Gamma(s)}\int_0^\infty W_t(z)t^{s-1}\dd t
=\frac{\Gamma(N/2-s)}{2^{2s}\pi^{N/2}\Gamma(s)}|z|^{-m}=d_{N,s}|z|^{-m}.
\]
Since $g_A\ge0$, Tonelli's theorem gives, for every $x\in\RN$,
\[
\frac1{\Gamma(s)}\int_0^\infty e^{t\Delta}g_A(x)t^{s-1}\dd t
=\I g_A(x)=u(x)<\infty.
\]
Since $u$ and $g_A$ are bounded, this representation allows us to apply \cite[Proposition 5.2, p.~795]{CS}, which gives \eqref{eq:regularity} with norm bounded by $C_{N,s}(\|u\|_\infty+\|g_A\|_\infty)$.

Next, to prove strict radial decrease, fix $a>0$ and $e\in\mathbb S^{N-1}$ and use the reflection notation $H_a,x^a$ of Proposition~\ref{prop:reduction}. Set $w_a(x)=u(x^a)-u(x)$. Since $u$ is radially nonincreasing and $|x^a|<|x|$ for $x\in H_a$, we have $w_a\ge0$ in $H_a$. Suppose that $w_a(x_0)=0$ for some $x_0\in H_a$. The two reaction values at $x_0$ and $x_0^a$ agree, so the pointwise equation and radial monotonicity of $\rho_A$ give
\[
Lw_a(x_0)=\rho_A(x_0^a)-\rho_A(x_0)\ge0.
\]
The function $w_a$ is bounded, continuous and antisymmetric, and its principal value exists by linearity and reflection invariance of $L$. Therefore, the zero-minimum consequence of \eqref{eq:reflectionmin}, established in the proof of Lemma~\ref{lem:symmetry}, gives $w_a\equiv0$ in $\RN$. Subtracting the equations for $u$ at $x^a$ and $x$ then yields $\rho_A(x^a)=\rho_A(x)$ for every $x\in\RN$. As in Lemma~\ref{lem:symmetry}, the two parallel reflection symmetries imply $\rho_A(x+2ae)=\rho_A(x)$, contradicting its nontriviality and compact support. Hence $w_a>0$ in $H_a$. For arbitrary $0\le r_1<r_2$, taking $a=(r_1+r_2)/2$ and $x=r_2e$ gives $u(r_1)>u(r_2)$.

Finally, to establish the exact asymptotic behavior, set $M_A=\int_{\RN}g_A(y)\dd y\in(0,\infty)$. Fix $\delta\in(0,1/2)$. For $|x|=r$ and $y\in B_{\delta r}$, we have $|x-y|\le(1+\delta)r$. The representation of $u$ thus gives
\[
r^mu(r)\ge d_{N,s}(1+\delta)^{-m}\int_{B_{\delta r}}g_A(y)\dd y.
\]
Since $g_A\in L^1(\RN)$, letting $r\to\infty$ yields
\[
\liminf_{r\to\infty}r^mu(r)\ge d_{N,s}(1+\delta)^{-m}M_A.
\]
For the upper bound, consider the annulus $E_{r,\delta}=\{x\in\RN:(1-\delta)r<|x|<r\}$. By radial monotonicity of $u$ and Tonelli's theorem,
\begin{align*}
r^mu(r)&\le\frac{r^m}{|E_{r,\delta}|}\int_{E_{r,\delta}}u(x)\dd x\\
&=d_{N,s}\int_{\RN}g_A(y)\left(\frac{r^m}{|E_{r,\delta}|}
\int_{E_{r,\delta}}|x-y|^{-m}\dd x\right)\dd y.
\end{align*}
If $y\in B_{\delta r}$, then $|x-y|\ge (1-2\delta)r$ for all $x\in E_{r,\delta}$, and consequently
\[
\frac{r^m}{|E_{r,\delta}|}\int_{E_{r,\delta}}|x-y|^{-m}\dd x
\le(1-2\delta)^{-m}.
\]
On the other hand, since $E_{r,\delta}\subset B_r$, \eqref{eq:kernelmean} yields, for every $y\in\RN$,
\begin{align*}
\frac{r^m}{|E_{r,\delta}|}\int_{E_{r,\delta}}|x-y|^{-m}\dd x
&\le C_{N,s}\frac{|B_r|}{|E_{r,\delta}|}\frac{r^m}{(r+|y|)^m}\\
&\le\frac{C_{N,s}}{1-(1-\delta)^N},
\end{align*}
where the last bound is independent of $r$ and $y$ for fixed $\delta$. Splitting the integral over $B_{\delta r}$ and its complement gives
\[
r^mu(r)\le d_{N,s}(1-2\delta)^{-m}M_A
+C_{N,s,\delta}\int_{\RN\setminus B_{\delta r}}g_A(y)\dd y.
\]
The last term tends to zero as $r\to\infty$, since $g_A\in L^1(\RN)$. We therefore obtain
\[
\limsup_{r\to\infty}r^mu(r)\le d_{N,s}(1-2\delta)^{-m}M_A.
\]
Letting $\delta\downarrow0$ in the lower and upper bounds proves \eqref{eq:asympt}. This completes the proof of Theorem~\ref{thm:main}(ii) and Corollary~\ref{cor:qualitative}.
\end{proof}

\section*{Statements and Declarations}
\noindent\textbf{Funding.} The author is supported by Ongoing Research Funding Program, (ORF-2027-57), King Saud
University, Riyadh, Saudi Arabia.

\noindent\textbf{Competing interests.} The authors declare no competing interests\\
\noindent\textbf{Data availability.} No datasets were generated or analysed during the current study.

\noindent\textbf{Use of generative AI.} None declared.


\begin{thebibliography}{99}
\bibitem{AGQ} S. Alarc\'on, J. Garc\'ia-Meli\'an and A. Quaas, \textit{Optimal Liouville theorems for supersolutions of elliptic equations with the Laplacian}, Ann. Sc. Norm. Super. Pisa Cl. Sci. (5) \textbf{16} (2016), 129--158. \url{https://doi.org/10.2422/2036-2145.201402_007}.
\bibitem{AS} S. N. Armstrong and B. Sirakov, \textit{Nonexistence of positive supersolutions of elliptic equations via the maximum principle}, Comm. Partial Differential Equations \textbf{36} (2011), 2011--2047. \url{https://doi.org/10.1080/03605302.2010.534523}.
\bibitem{BGT} I. Birindelli, G. Galise and E. Topp, \textit{Fractional truncated Laplacians: representation formula, fundamental solutions and applications}, NoDEA Nonlinear Differential Equations Appl. \textbf{29} (2022), Paper No. 26. \url{https://doi.org/10.1007/s00030-022-00757-4}.
\bibitem{BQ} R. Biswas and A. Quaas, \textit{Nonexistence of positive supersolutions for semilinear fractional elliptic equations in exterior domains}, Nonlinearity \textbf{38} (2025), Paper No. 095007. \url{https://doi.org/10.1088/1361-6544/AE0115}.
\bibitem{Bucur} C. Bucur, \textit{Some observations on the Green function for the ball in the fractional Laplace framework}, Commun. Pure Appl. Anal. \textbf{15} (2016), 657--699. \url{https://doi.org/10.3934/cpaa.2016.15.657}.
\bibitem{CS} L. A. Caffarelli and P. R. Stinga, \textit{Fractional elliptic equations, Caccioppoli estimates and regularity}, Ann. Inst. H. Poincar\'e Anal. Non Lin\'eaire \textbf{33} (2016), 767--807. \url{https://doi.org/10.1016/j.anihpc.2015.01.004}.
\bibitem{CDL} W. Chen, L. D'Ambrosio and Y. Li, \textit{Some Liouville theorems for the fractional Laplacian}, Nonlinear Anal. \textbf{121} (2015), 370--381. \url{https://doi.org/10.1016/j.na.2014.11.003}.
\bibitem{CLL} W. Chen, C. Li and Y. Li, \textit{A direct method of moving planes for the fractional Laplacian}, Adv. Math. \textbf{308} (2017), 404--437. \url{https://doi.org/10.1016/j.aim.2016.11.038}.
\bibitem{FQ} P. Felmer and A. Quaas, \textit{Fundamental solutions and Liouville type theorems for nonlinear integral operators}, Adv. Math. \textbf{226} (2011), 2712--2738. \url{https://doi.org/10.1016/j.aim.2010.09.023}.
\bibitem{GS} B. Gidas and J. Spruck, \textit{Global and local behavior of positive solutions of nonlinear elliptic equations}, Comm. Pure Appl. Math. \textbf{34} (1981), 525--598. \url{https://doi.org/10.1002/cpa.3160340406}.
\bibitem{GV} A. Grigor'yan and I. Verbitsky, \textit{Pointwise estimates of solutions to nonlinear equations for nonlocal operators}, Ann. Sc. Norm. Super. Pisa Cl. Sci. (5) \textbf{20} (2020), 721--750. \url{https://doi.org/10.2422/2036-2145.201802_011}.
\bibitem{KKP} J. Korvenp\"a\"a, T. Kuusi and G. Palatucci, \textit{A note on fractional supersolutions}, Electron. J. Differential Equations \textbf{2016} (2016), No.~263, 1--9.
\bibitem{K} M. Kwa\'snicki, \textit{Ten equivalent definitions of the fractional Laplace operator}, Fract. Calc. Appl. Anal. \textbf{20} (2017), 7--51. \url{https://doi.org/10.1515/fca-2017-0002}.
\bibitem{Landkof} N. S. Landkof, \textit{Foundations of Modern Potential Theory}, Grundlehren der mathematischen Wissenschaften, vol.~180, Springer-Verlag, Berlin--Heidelberg, 1972. \url{https://doi.org/10.1007/978-3-642-65183-0}.
\bibitem{MVS} V. Moroz and J. Van Schaftingen, \textit{Groundstates of nonlinear Choquard equations: Existence, qualitative properties and decay asymptotics}, J. Funct. Anal. \textbf{265} (2013), 153--184. \url{https://doi.org/10.1016/j.jfa.2013.04.007}.
\bibitem{LS} J. Schauder, \textit{Der Fixpunktsatz in Funktionalr\"aumen}, Studia Math. \textbf{2} (1930), 171--180. \url{https://doi.org/10.4064/sm-2-1-171-180}.
\bibitem{S} L. Silvestre, \textit{Regularity of the obstacle problem for a fractional power of the Laplace operator}, Comm. Pure Appl. Math. \textbf{60} (2007), 67--112. \url{https://doi.org/10.1002/cpa.20153}.
\bibitem{VS} J. Van Schaftingen, \textit{Explicit approximation of the symmetric rearrangement by polarizations}, Arch. Math. \textbf{93} (2009), 181--190. \url{https://doi.org/10.1007/s00013-009-0018-3}.
\end{thebibliography}
\end{document}